\documentclass[preprint, 10pt]{elsarticle}
\usepackage[utf8]{inputenc}
\usepackage[english]{babel}
\usepackage{amsmath}
\usepackage{amsthm}
\usepackage{amssymb}
\usepackage{amsfonts}
\usepackage{mathtools}
\usepackage{dsfont}
\usepackage{tikz}
\usepackage{graphicx}
\usepackage[colorlinks=true, allcolors=blue]{hyperref}
\usepackage{floatflt,epsfig}
\usepackage{lineno,hyperref}
\usepackage{cleveref}
\usepackage{enumerate}
\usepackage{colortbl}
\usepackage{array,tabularx,tabulary,booktabs}
\usepackage{longtable}
\usepackage{multirow}
\usepackage{wrapfig}
\usepackage{subcaption}
\usepackage{caption}
\usepackage[table]{xcolor}
\usepackage{adjustbox}
\usepackage{rotating}
\usepackage{arydshln}
\newcommand{\floor}[1]{\left\lfloor #1 \right\rfloor}
\newcommand{\ceil}[1]{\left\lceil #1 \right\rceil}
\usepackage{tabularray}
\newcolumntype{^}{>{\currentrowstyle}}

\journal{arXiv}
\newtheorem{lemma}{Lemma}

\newtheorem{theorem}{Theorem}
\newtheorem{corollary}{Corollary}

\newtheorem{proposition}{Proposition}

\DeclareMathOperator{\Alt}{\mathrm{Alt}}
\DeclareMathOperator{\Sym}{\mathrm{Sym}}

\usepackage{fullpage}

\begin{document}
\renewcommand{\abstractname}{Abstract}
\renewcommand{\refname}{References}
\renewcommand{\arraystretch}{0.9}
\thispagestyle{empty}
\sloppy

\begin{frontmatter}
\title{Generating the symmetric group by three prefix reversals-II}

\author[1]{Sa\'ul A.~Blanco}
\ead{sblancor@iu.edu}

\author[2,3]{Mikhail P.~Golubyatnikov}
\ead{mike_ru1@mail.ru}

\author[4,5,6]{Elena V.~Konstantinova\corref{cor1}}
\cortext[cor1]{Corresponding author}
\ead{e\_konsta@math.nsc.ru}

\author[7]{Austin Luo}
\ead{aluo@college.harvard.edu}

\author[2,3]{\\Natalia V.~Maslova}
\ead{butterson@mail.ru}

\address[1]{Indiana University, 700 N Woodlawn Ave, Bloomington, IN 47408, USA}

\address[2]{Krasovskii Institute of Mathematics and Mechanics UB RAS, 16 S.~Kovalevskaya Str., Yekaterinburg, 620077, Russia}

\address[3]{Ural Mathematical Center, 16 S.~Kovalevskaya Str., Yekaterinburg, 620077, Russia}

\address[4]{School of Mathematical Sciences, Hebei International Joint Research Center for Mathematics and Interdisciplinary Science, Hebei Key Laboratory of Computational Mathematics and Applications, Hebei Workstation for Foreign Academicians, \\ Hebei Normal University, Shijiazhuang  050024, P.R. China}

\address[5]{Sobolev Institute of Mathematics, Ak. Koptyug av. 4, Novosibirsk 630090, Russia}
\address[6]{Novosibirsk State University, Pirogova Str. 2, Novosibirsk, 630090, Russia}
\address[7]{Harvard University, 1 Oxford Street, Cambridge, MA, 02138, USA}

\begin{abstract}
Let $H$ be a group generated by exactly three distinct prefix reversals of length $n$ and let $\Omega=\{1,2,\ldots,n\}$ for a positive integer $n$. In an earlier paper, the authors studied necessary and sufficient conditions for $H=\Sym_n$. In this paper, we continue our study and develop group theory results. We establish that if the action of $H$ on $\Omega$ is primitive then $\Alt_n\leqslant H$. As a consequence, we provide a certificate of generation and non-generation of $\Sym_n$ by three prefix reversals, thus providing a complete answer to our original question. We also prove some earlier conjectures in the authors' previous paper.
\end{abstract}

\begin{keyword}
cubic pancake graph; prefix reversal; generating set; symmetric group
\vspace{\baselineskip}
\MSC[2010] 05C25\sep 05E15
\end{keyword}
% 05C25 graphs and groups
% 05E15 combinatorial problems concerning the classical groups;
\end{frontmatter}
%%%%%%%%%%%%%%%%%%%%%%%%%%%%%%%%%%%%%%%%%%%%%%%%%%%%%%%%%%%%%%%%%%%%%%%%%%%%%%%%%%%%%%%%%%%%%%%%%%%%%%%%%%%%%%%%%%%%%%%%%%%%%%%%%%

\section{Introduction}\label{sec0}

In this paper we continue to develop group--theoretical methods to characterize all the sets of three prefix reversals generating the symmetric group $\mathrm{Sym}_n$. A \emph{prefix reversal} $r_i \in \mathrm{Sym}_n, \ 1<i\leqslant n$, is an involution defined as follows:

\begin{equation} \label{e1}
r_i=\begin{pmatrix}
1 & 2 & \ldots & i-1 & i & i+1 & \ldots & n \\
i & i-1 & \ldots & 2 & 1 & i+1 & \ldots & n
\end{pmatrix},
\end{equation}
where $1<i\leqslant n$. Equivalently, $r_i$ is the product of $\lfloor i/2 \rfloor$ disjoint transpositions, $r_i=(1\ i)(2\ (i-1))\cdots(\lfloor i/2\rfloor\ (i+1-\lfloor i/2\rfloor))$. Multiplying any given permutation $\pi$ on $r_i$, we get a new permutation such that the order of the first $i$ elements is reversed while leaving the remaining $n-i$ elements of a given permutation fixed.

% It is known that the symmetric group is generated by $n-1$ prefix reversals $\{r_2,r_3,\ldots,r_n\}$, and the corresponding Cayley graph is called the \emph{pancake graph}~\cite{DW75}. Cubic pancake graphs were studied in~\cite{BS03} where combinatorial necessary conditions for a triple of distinct prefix reversals $\{r_i,r_j,r_k\}$ to generate the symmetric group were found. Based on these conditions, the following six generating sets of the symmetric group called {\it Bass-Sudborough triples} were found: $\{r_n,r_{n-1},r_2\}$ for any $n \geqslant 4$; $\{r_n,r_{n-1},r_3\}$ for any odd $n \geqslant 5$; $\{r_n,r_{n-1},r_{n-2}\}$ for any $n \geqslant 4$; $\{r_n,r_{n-1},r_{n-3}\}$ for any odd $n \geqslant 4$; $\{r_n,r_{n-2},r_3\}$ for any even $n \geqslant 6$; $\{r_n,r_{n-2},r_{n-3}\}$ for any $n \geqslant 5$. For each of these sets, it was shown that it is simulated by generating elements of the shuffle-exchange permutation network namely by the permutations written in a cycle notation as $(n\ 1\ 2\ \ldots \ n-1)$, $(2\ 3\ \ldots \ n\ 1)$, and $(1\ 2)$. Using the same approach, it was shown in~\cite{Gun22} that the set $\{r_n,r_{n-2},r_2\}$ for any odd $n \geqslant 5$ is also a generating set of the symmetric group. The set $\{r_n,r_{n-1},r_{n-2}\}$ is known as Big-3 flips, and the corresponding cubic pancake graph generated by this set is called the Big-3 pancake network~\cite{SW16}.

 In~\cite{BGKMN25}, the authors utilized a group-theoretical approach to obtain necessary and sufficient conditions for sets of three prefix reversals to generate the symmetric group. In particular, a complete characterization of all the generating triples containing $r_2,r_3,r_{n-1}, r_{n-2}$ for $n\geqslant 5$ was obtained. The authors made several conjectures which we are now able to prove. We also prove group-theoretical results pertaining groups generated by prefix reversals including a very useful result that says that if a group is generated by three prefix reversals is primitive then it has to contain the alternating group.

\subsection{Main results} In this paper, we continue our study of groups generated by three different prefix reversals.

We obtain the following three main results.

\begin{enumerate}
\item We prove that a primitive permutation group generated by three distinct prefix reversals contains the alternating group.
\item Using this structural theorem together with a detailed analysis of transitivity and block systems, we give a \textit{complete} arithmetic characterization of the triples $\{r_k,r_m,r_n\}$, with $2<k<m<n$, that generate $\Sym_n$.
\item We apply the characterization to resolve several conjectures from our earlier work, including an extremal formula for the number of possible middle generators, and inheritance under uniform shifts.
\end{enumerate}

Additionally, we also prove the \textit{triangular obstruction},~\cite[Conjecture 4]{BGKMN25} and study generating sets containing more than three prefix reversals. We prove that any $\lfloor n/2\rfloor+1$ distinct prefix reversals containing $r_n$ generate $\Sym_n$, and that this bound is sharp. This yields exact and sharp results for the minimum number of a randomly selected prefix reversals needed to guarantee generation of $\Sym_n$ with more than even chances. This threshold is $\floor{n/2}$ for odd $n$ and for even $n\geqslant 10$.

\subsection{Paper Organization}

The organization of the rest of the paper is as follows. In Section~\ref{sec:prelim}, we explain the necessary notation and elementary results used throughout the paper. Further, in Section~\ref{sec:special}, we develop the necessary results on special primitive permutation groups that are of interest by their own right. In Section~\ref{sec:results}, we include the reduction of the problem solution to investigation of transitivity and primitivity of the subgroup generated by three prefix reversals. In Section~\ref{sec:ArCrit} we formulate arithmetic criteria for when a triplet of distinct prefix reversals generate $\Sym_n$. We end the paper with some final remarks in Section~\ref{sec:final} that include a discussion of generating $\Sym_n$ utilizing more than three distinct prefix reversals.

% \begin{itemize}
%     \item Let $\langle r_n,r_{n-l},r_k\rangle $ with $2\leqslant k<n-l<n$. Suppose that either (i) $n$ is even and $l\geqslant k+1$, or (ii) $n$ is odd and $l\geqslant k+2$ then $\langle r_n,r_{n-l},r_k\rangle <\Sym_n$.
%     \item Consider $\langle r_n, r_{m},r_k\rangle $ with $2\leqslant k<m<n$ and
%     \[
%     F_k(n)=\{m:k<m<n\text{ and }\langle r_n,r_m,r_k\rangle =\Sym_n\}.
%     \]
%     Then
%     \[
%     \max_{n>k+1}|F_k(n)|=\begin{cases}
%         k+1,&\text{ if $k$ is even}; \\
%         \frac{k+1}{2},&\text { if $k$ is odd}.
%     \end{cases}
%     \]
%     \item {\color{red} Let $2\leqslant k<m<n$ and $H=\langle r_k,r_m,r_n\rangle$.} If $H$ is primitive (and thus transitive) then $H\in\{\Alt_n,\Sym_n\}$.
% \end{itemize} The first two results solve conjectures by the authors in~\cite{BGKMN25}. The last result is a powerful group theory result: it states that if the action of a group $H$ generated by exactly three distinct prefix reversals is primitive then $H\in\{\Alt_n,\Sym_n\}$. In particular, if $H$ also contains an odd permutation then $H\cong\Sym_n$.

\section{Preliminaries}\label{sec:prelim}

Let $\Omega$ denote the set $\{1,2,\ldots,n\}$, where $n$ is a positive integer. We furthermore denote by $\Sym_n$ and $\Alt_n$ the symmetric and alternating groups of degree $n$, respectively. For $\sigma,\pi\in\Sym_n$ we compose them using right-to-left multiplication such that  $\sigma\pi(i)=\sigma(\pi(i))$ for any $1\leqslant i\leqslant n$.

Let $G$ be a group acting on $\Omega$. The set $\mathcal{O}(x)=\{g\cdot x:g\in G, x\in \Omega\}$ is called \emph{the orbit} of $x$. Moreover, for $g\in G$ and $B\subseteq\Omega$ we use $g(B)$ to mean the set $\{g\cdot b:x\in\Omega \}$. If $B$ is non-empty and $g(B)=B$ or $g(B)\cap B$ then $B$ is called \emph{a block of primitivity}. If the action is transitive and $B$ is a block then the family $\{g(B):g\in G\}$ is a $G$-invariant partition of $\Omega$, and it is called a \emph{block system}. Every transitive action has two \emph{trivial} block systems: $\{\{x\}:x\in\Omega\}$ and $\{\Omega\}$. If the action is transitive and the only systems of blocks are the trivial blocks then the action is called \textit{primitive}, and \textit{imprimitive} otherwise.

% We now proceed to describe some  tools from group theory that will be needed in the proofs of our results. Let $G$ be a finite group acting on a finite set $\Omega$. The \textit{$G$-orbit of $x\in\Omega$}, or simply the \textit{orbit of $x$}, refers to the set $\{g(x) : g \in G\}$. The action is said to be {\it transitive} on $\Omega$ if for each $x, y \in \Omega$ there is $g\in G$ such that $g(x)=y$. A nonempty subset $B\subseteq \Omega$ is called a \emph{block of imprimitivity} (or simply a \emph{block}) for the action if for every $g\in G$ either $g(B) = B$ or $g(B)\cap B=\varnothing$, where $g(B)=\{g(b):b\in B\}$. Moreover, the family $\{g(B) : g\in G\}$ of translates of a block $B$ forms a $G$-invariant partition of $\Omega$, called a \emph{block system}. There are at least two block systems for every action: $\{x\}$ for $x\in \Omega$  and $\Omega$ itself, and one refers to these as \emph{trivial blocks}. The action of $G$ on $\Omega$ is \emph{primitive} if it is transitive and the only blocks are the trivial ones. Otherwise, a transitive action is said to be \emph{imprimitive}. Additionally, if $H$ is a proper subgroup of $G$, we write $H<G$.

In our proofs, we utilize a few results from group theory regarding generating sets of $\Sym_n$.

\begin{lemma}[{\rm\cite[Theorem~13.3]{W64}}]\label{WieLemma} Let $H \leqslant \text{Sym}(\Omega)=\Sym_n$ be a permutation group acting naturally on the set $\Omega=\{1, \ldots, n\}$ such that there exists a transposition $h \in H$. Then $H=\text{Sym}(\Omega)$ if and only if $H$ is primitive on $\Omega$.
\end{lemma}

The following fact is well-known, see, for example,~\cite[Theorem~1.1]{IradmusaTaleb}.

\begin{lemma}\label{lem:Gen_(2,n)} $H=\langle (1\ 2 \ldots \ n),(a\ b)\rangle=\Sym_n$, $1 \leqslant a < b \leqslant n$, if and only if $\gcd(b - a, n) = 1$.
\end{lemma}

A more general result relating to generating sets of $\Sym_n$ formed by one $n$-cycle and one transposition is proved in~\cite{Janusz}.

\begin{lemma}[{\rm\cite[Corollary 4]{Janusz}}]\label{lem:janusz} Let $\sigma$ be an $n$-cycle and $\tau=(a \ b)$ be a transposition. Let $q$ be an integer satisfying $\sigma^q(a)=b$. Then $\langle \sigma,\tau\rangle=\Sym_n$ if and only if $\gcd(q,n)=1$.
\end{lemma}

The following result proved in~\cite{IradmusaTaleb} is also used in our proofs.

\begin{lemma}[{\rm\cite[Theorem~1.3]{IradmusaTaleb}}]\label{lem:Gen_(3,n)}
    Let $G$ be the permutation subgroup of $\Sym_n$ generated by the $n$-cycle $ (1\ 2\ \ldots \ n)$ and the $3$-cycle $(a\ b\ c)$ with $1\leqslant a < c < b \leqslant n$. Then we have:

    $(i)$ if $n$ is even then $G=\Sym_n$ if and only if $\gcd(b-a,c-a,n)=1$;

    $(ii)$ if $n$ is odd then $G=\Alt_n$ if and only if $\gcd(b-a,c-a,n)=1$.
\end{lemma}

The following two results were obtained in~\cite{BGKMN25} to detect when the action of $\langle r_n,r_m,r_k\rangle$ on $\Omega$ is intransitive.

\begin{proposition}[{\rm\cite[Proposition~1]{BGKMN25}}] Let $H = \langle r_n, r_{n-l}, r_k\rangle$ for a sufficiently large $n$ and $1<k<n-l$. If $l\geqslant 2k+1$ then $H< \Sym_n$.
\end{proposition}

\begin{proposition}[{\rm\cite[Proposition~2]{BGKMN25}}] Let $H=\langle r_n, r_{n-l},r_k\rangle$ for $n \geqslant 6$ and $l \geqslant k+1$. If $l$ divides $n+1$ then  $$\Delta =\{t : l \mbox{ divides } t\}$$ is a proper $H$-invariant subset of $\Omega$ {\rm(}i.\,e. $\Delta$ is a union of $H$-orbits{\rm)}, therefore $H < \Sym_n$.
\end{proposition}

Having described the necessary lemmas, we are now ready to state and prove our main results.

\section{Special primitive group actions}\label{sec:special}

We follow \cite[Ch.~2]{KlLi} and \cite{Mazurov93}, see also~\cite{Cooperstein}. Consider $GL_n(q)$, where $p=p^l$ and $p$ is a prime, a group of non-degenerate $n\times n$ matrices over the field $GF(q)$ and let $V$ be the natural $n$-dimensional vector space over $GF(q)$ associated with the group $GL_n(q)$. Then $$SL_n(q)=\{g \in GL_n(q)\mid {\rm Det}(g)=1\}$$ is a normal subgroup of $GL_n(q)$. Moreover, $GL_n(q)=SL_n(q) \rtimes \langle g_\lambda \rangle$, where $g_\lambda={\rm diag}(\lambda, 1,\ldots,1)$ and $\langle \lambda \rangle = GF(q)^*$.  Set $\langle  \alpha \rangle= Aut(GF(q))$ with $\alpha: f \rightarrow f^p$. Let $\{v_1, \ldots, v_n\}$ be a basis of $V$ and $$\phi_\alpha (\sum_{i=1}^n \lambda_i v_i)= \sum_{i=1}^n \alpha(\lambda_i) v_i.$$ Then $\phi_\alpha$ normalizes $GL_n(q)$ and let $\Gamma L_n(q) = GL_n(q) \rtimes \langle \phi_\alpha \rangle.$ Note that if $M\in GL_n(q)$ then $M^{\phi_\alpha}$ is the matrix obtained from $M$ via element-wise application of $\alpha$.

Let $\mathfrak{i}: GL_n(q) \rightarrow GL_n(q)$ acts via $\mathfrak{i}(g)=(g^{-1})^t.$ Then $\mathfrak{i} \in Aut(GL_n(q))$ commutes with $\phi_\alpha$.

For $\nu \in GF(q)^*$ denote the matrix $diag(\nu,\ldots, \nu) \in GL_n(q)$ by $D_\nu^n$. Then $$Z(GL_n(q)) =\{ D_\mu^n \mid \mu \in GF(q))^*\}$$ is a characteristic subgroup of $GL_n(q)$, therefore, $Z(GL_n(q)) \unlhd \Gamma L_n(q)$.

It is easy to check that the group $\Gamma L_n(q)$ acts transitively on the set of $1$-dimensional subspaces of $V$ as well as on the set of $(n-1)$-dimensional subspaces of $V$. Moreover, the map $\mathfrak{i}$ permute stabilizers of $1$-dimensional and $(n-1)$-dimensional subspaces. Thus, these actions are equivalent. Kernels of both actions coincide with $Z(GL_n(q))$. Thus, the group $P\Gamma L_n(q) = \Gamma L_n(q)/Z(GL_n(q))$ also acts on the set of $1$-dimensional subspaces of $V$ as well as on the set of $(n-1)$-dimensional subspaces of $V$. Moreover, if $(n,q) \not \in \{(2,5), (2,7), (2,9), (2,11), (4,2)\}$ then these action give rise to minimal permutation representations of the group $PSL_n(q)$. Using~\cite{Atlas} for small cases, we easily conclude that each transitive action of the group $P\Gamma L_n(q)$ on $(q^n-1)/(q-1)$ points is equivalent to the natural action on the set of $1$-dimensional subspaces of the space $V$, on the other words, on the points of the projective geometry $PG(n-1,q)$.

Let $\overline{\phantom{x}}: \Gamma L_n(q) \rightarrow P\Gamma L_n(q)$ be the natural epimorphism. The following statement is a corollary of the Lang--Steinberg theorem~\cite[Theorem~21.7]{MalleTest} and is well-known, here we provide its proof for completeness.

\begin{lemma}\label{FieldAut}
Let $\overline{h} \in P\Gamma L_n(q)$ with $|\overline{h}|=2$. Then $l$ is even and $\overline{h}$ is conjugate in $P\Gamma L_n(q)$ to $\overline{\tau} = \overline{{\phi_{\alpha}}^{l/2}}$.
\end{lemma}

\begin{proof} First of all note that $|\phi_\alpha|=l$. Thus, if $l$ is odd then $PGL_n(q)$ is a normal subgroup of odd index in $P\Gamma L_n(q)$, therefore in this case, $P\Gamma L_n(q)$ contains each involution from $P\Gamma L_n(q)$.

Let $\tau=\phi_\alpha^{l/2}$ and $q=q_0^2$. We claim that if $A\in GL_n(q)$ with $(A\tau)^2=A\cdot A^\tau=D_\mu^n$ for some $\mu \in GF(q)^*$, then there is $B \in GL_n(q)$ with $A=B^{-1}B^\tau$ which implies that $(A\tau)^B=\tau$.

The equality $A\cdot A^\tau = D_\mu^n$ implies
$A^\tau \cdot A=\tau \cdot A\cdot A^\tau \cdot \tau = \tau \cdot D_\mu^n \cdot \tau = D_{\mu^{q_0}}^n$. Moreover, $A^\tau = A^{-1}\cdot D_\mu^n $, therefore, $A\cdot A^{\tau}=A^{\tau} \cdot A$. Thus, $\mu=\mu^{q_0}$ which implies $\mu \in GF(q_0)$. Note that by the Hilbert's Theorem 90 (see~\cite[Ch.~VI, \S~6, Theorem~6.3]{Lang}), the norm $N_{GF(q)/GF(q_0)}: GF(q) \rightarrow GF(q_0)$ defined via $\eta \rightarrow \eta \cdot \eta^{q_0}=\eta^{q_0+1}$ is a surjective map, therefore we can choose $\nu \in GF(q)$ such that $\mu=\nu^{q_0+1}$. Thus, without loss of generality we can assume that $\mu=1$ and $A^\tau=A^{-1}$.

Consider a connected linear algebraic group $GL_n(F)$, where $F$ is the algebraically close field of characteristic~$p$ and let  $\sigma: GL_n(F) \rightarrow GL_n(F)$ be its Frobenius endomorphism connected with the field $GF(q_0)$ and defined by element-wise raising the elements of a matrix to the power $q_0$ (see ~\cite[21.1]{MalleTest}). Then by the Lang--Steinberg theorem~\cite[Theorem~21.7]{MalleTest}, the Lang map $X \rightarrow X^{-1}\sigma(X)$ is surjective. Thus, there is a matrix $B$ defined formally over $F$ such that $A=B^{-1}\cdot \sigma(B)$. However, $A^{-1}=A^{\tau}$, and $A^{\tau}$ is obtained from $A$ via element-wise raising the elements of a matrix to the power $q_0$. Thus, $A^{-1}\cdot \sigma(A)=1$ and then $$1=A\cdot \sigma(A)=(B^{-1}\cdot \sigma(B))\cdot \sigma(B^{-1}\cdot \sigma(B))=B^{-1} \cdot \sigma^2(B).$$ And we have $\sigma^2(B)=B$, therefore, $B$ is really defined over $GF(q)$. Moreover, $\sigma(B)=B^\tau$ and $A=B^{-1}\cdot B^\tau$.
\end{proof}

\begin{lemma}\label{lem:fixed_points_of_PGL}
	Let $G = P\Gamma L_d(q)$ in its natural action on the $n=\frac{q^d-1}{q-1}$ points of $PG(d-1,q)$. Let $\delta$ be an involution of $G$, and suppose that $(d, q, n) \ne (2, 4, 5)$. Then
	$$
	|\operatorname{fix}(\delta)| \leqslant \frac{n}{2}.
	$$
\end{lemma}
\begin{proof}
	Assume first that $q$ is odd and $\delta \in PGL_d(q)$. Then $\delta =\overline{A}$, where $A \in GL_d(q)$ and $A^2 = D_\nu^d$. We claim that $\nu$ is a square.
	Indeed, if $\langle v \rangle \in PG(d-1,q)$ is a fixed point of $\delta$ then $Av = \mu v$ for some $\mu \in GF(q)^*$. On the other hand, $\mu^2v = A^2v = \nu v$, therefore $\nu = \mu ^2$. Thus, without loss of generality we may assume that $A^2 = D_1^d$, therefore the eigenvalues of $A$ are contained in the set $\{1,-1\}$. Let $k$ and $d-k$ be the dimensions of the eigenspaces $V^{+}$ and $V^{-}$ corresponding to the eigenvalues $1$ and $-1$, respectively. Note that the fixed points of $\delta$ are precisely the one-dimensional subspaces of $V$ contained either in $V^{+}$ or in $V^{-}$. Hence:
	$$
	|\operatorname{fix}(\delta)| = \frac{q^k-1}{q-1} + \frac{q^{d-k}-1}{q-1}
	= \frac{q^k + q^{d-k}-2}{q-1} \leqslant \frac{q + q^{d-1}-2}{q-1}
	\leqslant \frac{1}{2} \cdot \frac{q^{d}-1}{q-1} = \frac{n}{2}.
	$$
	Here the inequality $q^k + q^{d-k} \leqslant q + q^{d-1}$ follows from the convexity of the function $f(x) = q^x + q^{d-x}$ on $[1, d-1]$; the inequality $2(q^{d-1}+q-2) \leqslant q^d-1$ holds for any $d \geqslant 2$ and $q \geqslant 3$.
	
	Assume that $q$ is even and $\delta \in PGL_d(q)$. Then without loss of generality we can assume that $\delta = \overline{A}$, where $A^2-(D_1^d)^2=(A-D_1^d)^2=0$. The fixed points of $\delta$ are precisely the one-dimensional subspaces of $V$ contained in $\ker(A-D_1^d)$. Since $\delta \not =1$ we have $\dim \ker(A-D_1^d) \leqslant d-1$ which implies that
    $$
	|\operatorname{fix}(\delta)| \leqslant \frac{q^{d-1}-1}{q-1} \leqslant \frac{1}{2} \cdot \frac{q^{d}-1}{q-1} = \frac{n}{2}.
	$$
	
	Finally, let $\delta \in P\Gamma_d(q) \setminus PGL_d(q)$. Then by Lemma~\ref{FieldAut}, $q = q_0^2$ and $\delta$ is conjugate to the 'standard' field automorphism $\overline{\tau}$, and  by \cite[Lemma~1]{Lunardon99},
	$\operatorname{fix}(\delta) = \operatorname{fix}(\overline{\tau}) = PG(d-1, q_0)$.
	Since
	$$
	|PG(d-1, q)|=\frac{q_0^{2d}-1}{q_0^2-1} = \frac{q_0^d-1}{q_0-1} \cdot \frac{q_0^d+1}{q_0+1}= |PG(d-1, q_0)| \cdot \frac{q_0^d+1}{q_0+1},
	$$
	and $q_0^d+1 \geqslant 2(q_0+1)$ for $d \geqslant 2$, except in the single case $(d, q_0)=(2,2)$ for $(d, q) = (2, 4)$, we obtain that
	$$
	|\operatorname{fix}(\delta)| \leqslant \frac{1}{2} \cdot \frac{q^{d}-1}{q-1} = \frac{n}{2}.
	$$
\end{proof}

\begin{proposition}{\rm \cite[Theorem~1.2]{JonesGareth14}}\label{Gareth} Let $H$ be a primitive permutation group of degree $n$, not containing the alternating group $\Alt_n$ and containing a $k$-cycle, where $2 \leqslant k\leqslant n$. Then the following statements hold{\rm:}

$(1)$ $k\geqslant n-2${\rm;}

$(2)$ if $k=n$ then one of the following statements holds{\rm:}

$\mbox{ }$$\mbox{ }$$\mbox{ }$ $(a)$ $C_p \leqslant H \leqslant AGL_1(p)$, where $n=p$ is prime; or

$\mbox{ }$$\mbox{ }$$\mbox{ }$ $(b)$ $PGL_d(q) \leqslant H \leqslant P\Gamma L_d(q)$, where $n=\frac{q^d-1}{q-1}$
and $d\geqslant 2$ for some prime power $q$; or

$\mbox{ }$$\mbox{ }$$\mbox{ }$ $(c)$ $H=PSL_2(11)$, $M_{11}$, or $M_{23}$, with
		$n=11$, $11$ or $23$, respectively.

\end{proposition}

\begin{corollary}\label{FixedPoints} Let $H$ be a primitive permutation group of degree $n$, not containing the alternating group $\Alt_n$ and containing an $n$-cycle, and let $\delta \in H$ be an involution. Then $|\operatorname{fix}(\delta)| \leqslant \frac{n}{2}.$
\end{corollary}

\begin{proof} Assume that statement~$(a)$ of Proposition~\ref{Gareth} holds, i.\,e. $\delta$ in $AGL_1(p)$, where $p$ is a prime. Then it is easy to check that $\delta$ acts on $GF(p)$ via $\delta(x) = -x + \mu$ for some $\mu \in GF(p)$, and it is easy to see that $$
	\operatorname{fix}(\delta) = \begin{cases}
		\{\frac{\alpha}{2}\}, & p \ne 2; \\
		\varnothing,              & p = 2.
	\end{cases}
	$$ Thus, $|\operatorname{fix}(\delta)| \leqslant 1\leqslant \frac{p}{2} = \frac{n}{2}$.

\smallskip
Assume that case $(b)$ of Proposition~\ref{Gareth} holds. Note that if $(d,q)=(2,4)$ then we have: $$PSL_4(2)\cong \Alt_5 \leqslant H \leqslant P\Gamma L_2(4)$$ and $H$ acts on $n=\frac{4^2-1}{4-1}=5$ points. Thus, in this case, $\Alt_n \leqslant H$. Therefore, we can assume that $(d,q,n)\not = (2,4,5)$ and then $|\operatorname{fix}(\delta)|\leqslant \frac{n}{2}$ by Lemma~\ref{lem:fixed_points_of_PGL}.

\smallskip

Finally, let statement $(c)$ of Proposition~\ref{Gareth} holds. Then by~\cite{Atlas}, in each case, $H$ has a unique conjugacy class of involutions. Let $n=11$. The group $M_{11}$ has a subgroup isomorphic to $PSL_2(11)$. Thus, it is sufficient to prove the statement of Lemma for $PSL_2(11)$. By~\cite{Atlas}, the group $PSL_2(11)$ has a unique (up to equivalence) permutation representation of degree $11$, and by GAP~\cite{GAP}, each element of order $2$ has exactly $3$ fixed points in this permutation representation. If  $m=23$, the group $M_{23}$ has a unique (up to equivalence) permutation representation of degree $23$, and by GAP~\cite{GAP}, each element of order $2$ from  $M_{23}$ has exactly $7$ fixed points in this permutation representation.
\end{proof}

\section{Primitive case}\label{sec:results}

\subsection{Groups containing a special $n$-cycle}\label{sec:n-cycle}

\smallskip
\begin{proposition}\label{thm:n-cycle}
    Let $H = \langle r_k, r_m, r_n \rangle$, where $2 \leqslant k < m \leqslant n-1$. Suppose that $H$ contains the cycle $\sigma = (1, 2, \ldots, n)$.
    Then $H \in \{\Alt_n, \Sym_n\}$ if and only if $\gcd(2, k+1, n) = 1$ or $\gcd(2, m+1, n) = 1$.

    Equivalently, $\Alt_n\leqslant H$ if and only if $n$ is odd or at least one of $k,m$ is even.
\end{proposition}

\begin{proof}
    Let $2 \leqslant u \leqslant n-2$. Then by direct computations, we obtain the following 3-cycle:
    \begin{align*}
	    w(u) &= (r_u \sigma)^2 \cdot (r_u \sigma^{-1})^2 = (1 \; u\; u+2).
    \end{align*} Suppose $n$ is even and both $k$ and $m$ are odd. Consider
    $$\mathcal{B}_1 = \{t \mid t \equiv 1\pmod{2}\} \quad \text{and} \quad \mathcal{B}_2 = \{t \mid t \equiv 0\pmod{2}\}$$
    and show that $\mathcal{B}_1$ and $\mathcal{B}_2$ are blocks of imprimitivity of the group $H$.
    Indeed,
    $r_n(\mathcal{B}_i)=\mathcal{B}_j$ for $j\in \{1,2\}\setminus\{i\}$,
    $r_k(\mathcal{B}_i)=\mathcal{B}_i$, and
    $r_m(\mathcal{B}_i)=\mathcal{B}_i$.

    Conversely, suppose that $n$ is odd or at least one of $k,m$ is even. Choose $l\in \{k,m\}$ such that
    \[
        2\leqslant l\leqslant n-2 \qquad\text{and}\qquad \gcd(2,l+1,n)=1.
    \]
    Such a choice is always possible: if $n$ is odd then take $l=k$; if $n$ is even then choose an even number among $\{k,m\}$, this number cannot be equal to $n-1$.

    We have $w(l)=(1\; l\; l+2)\in H$ since $r_l \in H$ and $\sigma\in H$. Moreover, $\gcd(l-1,l+1,n)=\gcd(2,l+1,n)=1$ and by Lemma~\ref{lem:Gen_(3,n)} we have $\Alt_n \leqslant \langle \sigma,w(l)\rangle\leqslant H$. Hence, $H\in\{\Alt_n,\Sym_n\}$.

    %Now suppose that $\gcd(2, a+1, n) = 1$ or $\gcd(2, b+1, n) = 1$. Without loss of %generality, assume $a$ is even.
    %Consider $H_1 = \langle w(a), \sigma \rangle \leq H$; by Lemma \ref{lem:Gen_(3,n)} we %have $H_1 \in \{\Alt_n, \Sym_n\}$, and therefore
    %$H \in \{\Alt_n, \Sym_n\}$.
    % {\color{blue}Saul says: This proof does not seem correct to me... the WLOG doesn't seem correct to me when $n$ is odd...}

    % {\color{purple}Mike says:  Actually, using WLOG here doesn't seem entirely correct. If $n$ is odd, then both gcds are automatically equal to 1. In this case, to apply the lemma, it suffices to choose $k = a < b \le n-1$. Then, $w(k)$ will yield a 3-cycle, and by the lemma, $H$ contains $Alt_n$. I made the necessary adjustments.}
\end{proof}

\begin{theorem}\label{thm:complementary}
 	Let $H = \langle r_{k}, r_{n-k}, r_n \rangle$, with $2 \leqslant k \leqslant n-2$ and $\gcd(n, k) = 1$. The following statements hold.
    \begin{enumerate}
        \item If $n$ is even then $H$ is imprimitive.
        \item If $n$ is odd then
        \[
        H=\begin{cases}
            \Alt_n,&\text{ if } n\equiv 1\pmod 4\text{ and }k\equiv 0,1\pmod 4;\\
            \Sym_n,&\text{ otherwise}.
        \end{cases}
        \]
    \end{enumerate}
\end{theorem}

\begin{proof}
   Let us consider $\sigma^* = r_{n-k} r_{n} r_k$. Note that $\sigma^*(x) = x + k \pmod{n}$, hence, $\sigma^*$ is an $n$-cycle. Since $gcd(n,k)=1$, there exist a positibe integer $\alpha$ such that $\alpha k \equiv 1 \pmod{n}$. Then
    $$
        \sigma = (\sigma^*)^\alpha = (1, 2, \dots, n)\in H.
    $$
 %    By Proposition \ref{thm:n-cycle}, we have $G \in \{\Alt_n, \Sym_n\}$ if and only if
 %    $d = \gcd(2, k+1, n) = 1$.
 %   Notice that
	% $$
	% 	d =
	% \begin{cases}
	% 	1, & \text{if $n$ is odd}, \\[6pt]
	% 	1, & \text{if $n$ is even and $k$ is even}, \\[6pt]
	% 	2, & \text{if $n$ is even and $k$ is odd}.
	% \end{cases}
	% $$
If $n$ is even and $\gcd(n,k)=1$ then $n-k$ and $k$ are odd. Thus, $r_k$ and $r_{n-k}$ preserve each of parity classes
$$\mathcal{B}_1 = \{t \mid t \equiv 1\pmod{2}\} \quad \text{and} \quad \mathcal{B}_2 = \{t \mid t \equiv 0\pmod{2}\}$$ whereas $r_n$ interchanges them. Therefore, $H$ is imprimitive in this case.

If $n$ is odd, then $H \in \{\Alt_n, \Sym_n\}$ by Proposition \ref{thm:n-cycle}. Recall that the parity of $r_i$ is given by $\mathrm{sgn}(r_i)=(-1)^{\lfloor i/2\rfloor}$. So $H=\Sym_n$ precisely when not all three its generators are even permutations. Indeed, if $n\equiv3\pmod4$ then $r_n$ is an odd permutation.  If $n\equiv1\pmod4$, then all three generators are even permutations exactly when $k\equiv0$ or $1\pmod4$. Finally, if $k\equiv2$ or $3\pmod4$ then $r_k$ is an odd permutation. This completes the proof.
\end{proof}

\subsection{Some intransitivity and imprimitivity obstructions}

\smallskip

The following theorem confirms~\cite[Conjecture 4]{BGKMN25}.

\begin{theorem}[Triangular obstruction]\label{thm:conj4}
    Let $H=\langle r_n,r_{n-l},r_k\rangle$, where $2\leqslant k<n-l<n$. Suppose that one of the following statements holds{\rm:}

    {\rm $(i)$} $n$ is even and $l\geqslant k+1${\rm;}

    {\rm $(ii)$} $n$ is odd and $l\geqslant k+2$.

    Then $H<\Sym_n$.
\end{theorem}

\begin{proof}
    Consider the graph $\Gamma$ with vertex set $V(\Gamma)=\Omega=\{1,2,\ldots,n\}$ and edge set $$E(\Gamma)=\{\{i,j\} \mid i,j \in \Omega \mbox{ and } t\in\{n,n-l,k\}, r_t(i)=j\},$$
    that is, the edges of $\Gamma$ are given by the transpositions in the disjoint cycle decomposition of $r_n,r_{n-l}$, and $r_k$. Moreover, if $r_t(i)=j$ we call $\{i,j\}$ an t-edge. By construction, the number of edges of $\Gamma$ is as follows:
    \[
    \floor{\frac{n}{2}}+\floor{\frac{n-l}{2}}+\floor{\frac{k}{2}}.
    \]

$(i)$ If $n$ is even then $\floor{\frac{n}{2}}=\frac{n}{2}$ and $l\geqslant k+1$, then $n-l+k\leqslant n-1$. Therefore, we have:
    \[
    \floor{\frac{n}{2}}+\floor{\frac{n-l}{2}}+\floor{\frac{k}{2}}\leqslant \floor{\frac{n}{2}}+\floor{\frac{n-1}{2}}\leqslant\frac{2n-2}{2}=n-1.
    \] If $H$ is transitive on $\Omega$, then $\Gamma$ is connected and, therefore, it must be a tree with $n-1$ edges. In this case, in $\Gamma$ there is a unique path between any two different vertices. We create a coloring of $\Gamma$ as follows. Let vertex $1$ has red color, and each vertex $i$ has red color if the number of $n$-edges in the path between $1$ and $i$ is even and blue color otherwise. It is easy to see that $r_k$ and $r_{n-l}$ preserve these color classes and $r_n$ swaps them.  Thus, color classes for a non-trivial block system of $H$, therefore, $H<\Sym_n$.

    $(ii)$ If $n$ is odd and $l\geqslant k+2$, then $n-l+k\leqslant n-2$ and we have:
        \[
    \floor{\frac{n}{2}}+\floor{\frac{n-l}{2}}+\floor{\frac{k}{2}}\leqslant \floor{\frac{n}{2}}+\floor{\frac{n-2}{2}}\leqslant\frac{2n-4}{2}=n-2,
    \] and, therefore, $\Gamma$ cannot be connected. Thus, $H$ does not act transitively on $\Omega$ and, hence, $H<\Sym_n$.
\end{proof}

Theorem~\ref{thm:conj4} can be used to establish one side of~\cite[Conjecture 5]{BGKMN25}.

\begin{corollary}\label{cor:upper_bound} Let
\[F_k(n):=\{m : k<m<n,\langle r_n,r_m,r_k\rangle=\Sym_n\}
\]
then
\[\max_{n>k+1}|F_k(n)|\leqslant \begin{cases}
    k+1, &\text{if $k$ is even;}\\
 \frac{k+1}{2}, &\text{if $k$ is odd.}
\end{cases}
\]
\end{corollary}
\begin{proof}
Let us set $m=n-l$ and $H=\langle r_n,r_m,r_k\rangle$. Notice that Theorem~\ref{thm:conj4} gives that if $n$ is even and $H=\Sym_n$ then $k+m\geqslant n$. Moreover, if $n$ is odd and $H=\Sym_n$ then $k+m\geqslant n-1$. Therefore, we have:
    \[
    F_k(n)\subseteq
    \begin{cases}
    \{n-k,n-k+1,\ldots,n-1\},&\text{if $n$ is even;}\\
    \{n-k-1,n-k,\ldots,n-1\},&\text{if $n$ is odd.}
    \end{cases}
    \] Thus, $|F_k(n)|\leqslant k+1$ for all $n>k+1$.

    Let us further assume that $k$ is odd. We prove that only even values of $m$ need to be considered. Let us recall that odd-indexed prefix reversals preserve the sets $\mathcal{B}_o=\{a\leqslant n:a\text { odd}\}$ and $\mathcal{B}_e=\{a\leqslant n:a\text { even}\}$. Hence, not all $n,m,k$ can be odd as then the action of $H$ on $\Omega$ would not be primitive. This means that if $n$ is odd then $m$ must be even. If $n$ is even then $r_m,r_k$ would preserve $\mathcal{B}_0$ and $\mathcal{B}_e$ while $r_n$ would swap them. Thus, the action of $H$ would be imprimitive. Therefore, $m$ needs to be even in this case as well. If $k$ is odd then only even values of $m$ in $k<m<n$ need to be considered. Putting it all together we obtain:
    \[
    \max_{n>k+1}|F_k(n)|\leqslant
    \begin{cases}
        k+1,&\text{if $k$ is even};\\
        \frac{k+1}{2}, &\text{if $k$ is odd}.
    \end{cases}
    \]
\end{proof}

\subsection{Primitive groups generated by three reversals}

\smallskip

We prove our main group theory result in this subsection. The following theorem holds.

\begin{theorem}\label{thm:prim_theorem}
	Let $H=\langle r_k, r_m, r_n\rangle$, where $2 \leqslant k < m < n$, and assume that $H$ is primitive on $\Omega$. Then $H \in \{\Alt_n, \Sym_n\}$.
\end{theorem}

%: if a group $H$ is generated by three different reversals is primitive, then $H\in\{\Alt_n,\Sym_n\}$. We first establish a few preliminary lemmas.

Set $$c = k + m - n,$$ $$l = n - c = 2n - k - m, \mbox{ and }$$ $$s = n - m = k - c.$$

Proof of Theorem~\ref{thm:prim_theorem} is established in the following two assertions.

\begin{proposition}\label{lem:c_non_minus1_lemma}
	Let $H=\langle r_k, r_m, r_n\rangle$, where $2 < k < m < n$, and assume that $H$ is primitive on $\Omega$. Then $c \geqslant -1$ and the following statements hold{\rm:}
	\begin{enumerate}
		\item[$(1)$] if $c > 0$ and $l \mid c$ then $H$ contains an $l$-cycle{\rm;}
		\item[$(2)$] if $c > 0$ and $l \nmid c$ then $H$ contains a $\left(2\left\lfloor\frac{c}{l}\right\rfloor + 3\right)$-cycle{\rm;}
		\item[$(3)$] if $c \geqslant 0$ then $H \in \{\Alt_n, \Sym_n\}$.
	\end{enumerate}
\end{proposition}

\begin{proof} The inequality $c \geqslant -1$ follows directly from Theorem~\ref{thm:conj4}.

Suppose that $c > 0$. Note that $k \equiv m \equiv n \pmod{\gcd(s, l)}$. If $\gcd(s, l) >1$, then the sets $$\mathfrak{B}_i=\{ x \in \Omega \mid x \equiv i \pmod{\gcd(s, l)}\}$$ form a non-trivial block system of $H$.  Thus, since $H$ is primitive, we have $\gcd(s, l) = 1$.
	
	Let $c = tl + d$, where $0 \leqslant d < l$. Consider $h=r_k r_n r_m \in H$. Direct computations give the following:
	$$
	h(x)=
	\begin{cases}
		c + 1 - x, & 1 \leqslant x \leqslant c; \\
		x + s,     & c < x \leqslant m; \\
		x + s - l, & m < x \leqslant n.
	\end{cases}
	$$
	Consequently, we have $h=r_c L^s, \mbox{ where }
	L=(c + 1, c + 2, \dots, n)$. Indeed, $r_c$ acts as $x\mapsto c + 1 - x$ on
	$\{1, \dots, c\}$, whereas the cycle $L=(c + 1, c + 2, \dots, n)$
	satisfies:
	$$
	L^s(x)=
	\begin{cases}
		x + s, & c < x \leqslant n-s=m;\\
		x + s-l, & m < x \leqslant n.
	\end{cases}
	$$ Moreover, the supports of $r_c$ and $L$ are disjoint.

    Assume that $d = 0$, i.\,e. $l \mid c$.

    We claim that in this case $l$ is odd and then $h^2$ is an $l$-cycle, proving statement $(1)$. Indeed, if $l$ is even, then since $\gcd(s, l) = 1$, we have $s$ is odd. Since $l \mid c$, we easily conclude that $n$ is even while both $m$ and $k$ are odd. Thus, in this case the sets     $$\mathcal{B}_1 = \{t \mid t \equiv 1\pmod{2}\} \quad \text{and} \quad \mathcal{B}_2 = \{t \mid t \equiv 0\pmod{2}\}$$ form a non-trivial block system for $H$ which gives a contradiction to primitivity of $H$.

\smallskip

    Assume that $d>0$, i.\,e. $l \nmid c$. We claim that there exists an odd integer $u$ satisfying the congruence $us \equiv 1 \pmod l$. Indeed, if $l$ is even then $s$ is odd and every solution of the congruence $us \equiv 1 \pmod l$ is automatically odd;
	if $l$ is odd and a chosen solution $u_0$ of the congruence is even then $u=u_0+l$ is odd and satisfies the same congruence.

    Let $w = r_nh^u$. Then
	$$
	w(x)=
	\begin{cases}
		x + l, & 1 \leqslant x \leqslant c;\\
		n - x, & c < x < n;\\
		l, & x = n.
	\end{cases}
	$$
    For each $r$ with $1 \leqslant r \leqslant l$, set $$m_r = \left\lfloor \frac{n-r}{l} \right\rfloor =
	\begin{cases}
	t + 1, & 1 \leqslant r \leqslant d;\\
		t, & d < r \leqslant l.
	\end{cases}
	$$
    %and
    %$${\cal C}_r =(r, r+l, r + 2l, \dots, r + m_rl).
	%$$
    %consider the following finite sequences:
	%$$
	%{\cal C}_r = (r, r+l, r + 2l, \dots) \cap \{1, 2, \dots, n\} = (r, r+l, r + 2l, \dots, r + m_rl),
	%$$
	%where
	%$$
	%m_r = \left\lfloor \frac{n-r}{l} \right\rfloor =
	%\begin{cases}
	%	t + 1, & 1 \leqslant r \leqslant d;\\
	%	t, & d < r \leqslant l.
	%\end{cases}
	%$$
	Then for each $i$ with $0 \leqslant i < m_r$ we have $r + il \leqslant c$ and $w(r + il) = r + il + l = r + (i+1)l$.
	% Indeed, if $1 \le r \le d$, then $r + il \le d + tl = c$. If $d < r \le l$, then $r + il \le l + (t-1)l=lt \le lt+d = c$.
	Now consider $x_r = r + m_rl$.
	If $1 \leqslant r < d$ then $c < x_r < n$, and we have:
	$$
	w(x_r) = n - x_r = ((t+1)l+d) - (r+(t+1)l) = d-r \leqslant l.
	$$
	If $r = d$ then $x_d = d + (t+1)l = d+tl + l = c + l = n$, and hence $w(x_d) = w(n) = l$.
	If $d < r \leqslant l$, then again $c < x_r < n$ and we have:
	$$
	w(x_r) = n - x_r = ((t+1)l+d) - (r + tl) = d-r+l \leqslant l.
	$$
	Thus, in all cases, $w(x_r) \leqslant l$ and
    $w(x_r) \equiv d - r \pmod{l}$.
    Therefore, a cycle of $w$ starting from $r$ have length $t+2$ or $2t+4$ if $1\le r<d$; $t+1$ or $2t+2$ if $d<r<l$; or $2t+3$ if $r=d$.

    Set $z=lcm(2t+2,2t+4)$ and not that $(z,2t+3)=1$. Thus, $w^z$ is a cycle of length $2t+3=\left(2\left\lfloor\frac{c}{l}\right\rfloor + 3\right)$. This proves statement~$(2)$.

    %the last element $x_r$ is mapped to the first element of a possibly different sequence ${\cal C}_{\varphi(r)}$, where $$ \varphi(r) \equiv d - r \pmod{l}.$$

	%Since $\varphi(\varphi(x)) = x$ every cycle of $W$ is obtained by combining one or two sequences ${\cal C}_r$ and ${\cal C}_{\varphi(r)}$.
	
	%If $1 \leqslant r < d$ then both sequences $\mathcal C_r$ and $\mathcal C_{d-r}$ have length $t+2$, and the corresponding cycle of $W$ has length $2t+4$, or length $t+2$ if $\varphi(r) = r$.
	
	%If $d < r < l$ then both sequences have length $t+1$, and the corresponding cycle has length $2t+2$, or length $t+1$.
	
	%If $r = d$ then the sequences $\mathcal C_r$ and $\mathcal C_l$ of lengths $t+2$ and $t+1$, respectively, are joined. Thus, together they form the following cycle:
	%$$
	%\Delta= (d, d+l,\dots,n, l, 2l, \dots,(t+1)l)
	%$$
	%of length $2t+3$.
	
	%Set $M = \operatorname{lcm}(t+1, t+2, 2t+2, 2t+4) = \operatorname{lcm}(2t+2, 2t+4)$.
	%Observe, that $\gcd(M, 2t+3) = 1$. Therefore, $W^M = \Delta^M$ is a cycle of length $2t+3$.
\smallskip

For $n < 10$, statement~$(3)$ can be verified directly. Thus, we can assume that $n \geqslant 10$.
	
If $c = 0$ then $h^u = (1, 2, \dots, n)$, and the assertion follows from Proposition~\ref{thm:n-cycle}.

Assume that $c>0$.  If $c = 1$ then $h^u = (2, 3, \dots, n)$, therefore $w^2=(r_n h^u)^2 = (1, n-1, n)$. If $c = 2$ then $h^u = (1, 2)(3, 4, \dots, n)$, $w^2=(r_n h^u)^2 = (2, n-2, n)$. If $c \geqslant 3$, then $l \leqslant n - 3$. If $n \geqslant 10$, then $2\left\lfloor \frac{n}{3} \right\rfloor \leqslant n-4$, and hence, we have:
    % t = floor(c/l) = floor((n+l)/l) = floor(n/l) + 1
	$$
	2t + 3 = 2(t+1) + 1 \leqslant 2 \left\lfloor \frac{n}{3} \right\rfloor + 1 \leqslant n-3.
	$$ In each case, we obtain a non-trivial cycle of length at most $n-3$, and Proposition~\ref{Gareth} implies statement~$(3)$.
\end{proof}

\begin{proposition}\label{lem:c_eq_minus1_lemma} Let $H=\langle r_k, r_m, r_n\rangle$, where $2 < k < m < n$, is primitive and $c = k + m - n = -1$. Then $H \in \{\Alt_n, \Sym_n\}$.
\end{proposition}
\begin{proof}
We have $s = k + 1$, and let $h=r_k r_n r_m \in H$. Direct computations give the following{\rm:}
	$$
	h(x)=
	\begin{cases}
		x + s,         & 1 \leqslant x \leqslant m; \\
		s,             & x = m + 1; \\
		x + s - (n + 1), & m+2=n-s+2 \leqslant x \leqslant n.
	\end{cases}
	$$

We claim that $gcd(s,n+1)=1$. Indeed, otherwise the set $\{x  \mid x \mbox{ is divisible by } gcd(s,n+1) \}$ is a proper $H$-invariant subset of $\Omega$ which contradicts to primitivity of $H$. Then it can be proved by direct computations that $h$ is a $n$-cycle. Moreover, since $c=-1$ and $k<m$, we have that the involution $r_k \in H$ fixes more that $\frac{n+1}{2}$ points. Now Corollary~\ref{FixedPoints} implies that $\Alt_n \le H$.

\end{proof}

We are now ready to complete proof of Theorem~\ref{thm:prim_theorem}. For $k=2$, the condition $r_2=(1\;2)\in H$ and so Lemma~\ref{WieLemma} imply that $H$ is primitive. If $k>2$, then theorem follows directly from Propositions~\ref{lem:c_non_minus1_lemma} and~\ref{lem:c_eq_minus1_lemma}.

\section{Arithmetic criteria}\label{sec:ArCrit} % Feel free to move.

\begin{theorem}\label{thm:criteria}
	Let $H=\langle r_k, r_m, r_n\rangle$, where $2 < k < m < n$, $$c = k + m - n,$$ $$l = n - c = 2n - k - m,$$ $$s = n - m = k - c.$$ Then $\Alt_n \leqslant H$ if and only if one of the following conditions holds{\rm:}

$(1)$ $c = -1$, $n$ is odd, $\gcd(k+1, n+1) = 1$, and $k + 1 \nmid n${\rm;}

$(2)$ $c \geqslant 0$, $\gcd(s, l) = 1$, and at least one of the numbers $n$ or $c$ is odd.

\medskip

\noindent Further, if $\Alt_n \leqslant H$ and one of $r_k,r_m,$ or $r_n$ is an odd permutation, then $H=\Sym_n$.
\end{theorem}
\begin{proof}
    By Theorem \ref{thm:prim_theorem}, it suffices to characterize primitivity, since $\Alt_n$ is primitive for $n\geqslant 5$. If $H$ is primitive, the proof of Theorem~\ref{thm:conj4} gives $c\geqslant -1$, with $n$ odd when $c=-1$. Moreover, $d=\gcd(s,l)=1$. Indeed, since $k\equiv m\equiv n\pmod d$ then the orbit of $x$ contains only the residues $x$ and $n+1-x$ modulo $d$. Thus, $d>2$ implies intransitivity since $d\leqslant s<n$. For $d=2$, all three lengths have the same parity. Odd lengths preserve point parity while even lengths preserve consecutive pairs. If $n, c$ are both even then coprimality forces $k, m$ to be odd, and the parity blocks
    \[
        \mathcal{B}_1 = \{t \mid t \equiv 1\pmod{2}\} \quad \text{and} \quad \mathcal{B}_2 = \{t \mid t \equiv 0\pmod{2}\}
    \]
    exclude primitivity.

    When $c=-1$ we have $s=k+1$ and $l=n+1$. If $s\mid n$ then the consecutive intervals of length $s$ form a nontrivial block system. Here $r_k=r_{s-1}$ acts inside the first interval while $r_m=r_{n-s}$ and $r_n$ permute whole intervals. The necessity part is proven.

    For sufficiency in (2), the case $c=0$ follows directly from Theorem \ref{thm:complementary}. Suppose $c>0$ and put $C=\{1,\ldots,c\}$, $R=\{c+1,\ldots,n\}$. By direct computation in Proposition \ref{lem:c_non_minus1_lemma} we have:
    \begin{align*}
        P &= (r_k r_n r_m)^u=r_c(c+1,\ldots,n); \\
        W &= r_nP,
    \end{align*}
    where $u$ is odd, $us \equiv 1 \pmod{l}$, and $r_1 = 1$.
    Since $P$ is a cycle on $R$, for $x \in C$ we have $W(x) = x + l$. Hence, there exists $i$ such that $W^{i}(x) = x + il \in R$ and $\langle P, W\rangle \leqslant H$ is transitive.

    Let $\mathcal{B}$ be a block and both $C \cap \mathcal{B} \ne \varnothing$ and $R \cap \mathcal{B} \ne \varnothing$. Since $P^2 = L^2$ then we have that $P^2$ fix $C$ pointwise and
    \[
    P^2(\mathcal{B}) \cap \mathcal{B} \supseteq P^2(\mathcal{B} \cap C) = \mathcal{B} \cap C \ne \varnothing.
    \]
    Thus, $P^2(\mathcal{B}) = \mathcal{B}$.

    Suppose $R\not\subseteq \mathcal{B}$.  If $l$ is odd then $P^2 = (c+1,\ldots,n)^2$ is an $l$-cycle and $P^2$ is transitive on $R$. But in this case $R \cap \mathcal{B} = R$ and
    $R \subseteq \mathcal{B}$, a contradiction. Hence, $l$ is even and $s$ is odd. Moreover, $n$ and $c$ both are odd, and $k$ and $m$ are even.  % l = 0 mod(2) => [gcd(s,l) = 1] s = 1 mod(2) => [l = n-c] n, c have same parity => [(2) and at least one of the numbers n or c is odd] => $n$ and $c$ both odd => a = c+s - even and b = n-s even.
     Since $l$ is even then $L^2$ have exactly two orbits. Since $R \cap \mathcal{B}$ nonempty and $P^2$-invariant they equal to one of such orbit and the others lie in $P(\mathcal{B})$. As all remaining blocks lie in $C$ then $P^2$ fixes every block. Let $\Delta$ be the system of $b$ blocks. For $g\in H$, denote by $\bar g$ the permutation of $\Delta$ induced by $g$. Since $H$ is transitive we have $b \mid n$, $1 < b < n$, and $b$ is odd. Let $K = \langle P, r_n \rangle$ acting transitive on $\Delta$. Since $\bar W=\bar r_n\bar P$ and $\bar P^2=\bar r_n^2=1$ then we have:
    \[
        \bar r_n\bar W\bar r_n = \bar P\bar r_n = (\bar r_n\bar P)^{-1} = \bar W^{-1}.
    \]

    Thus, the subgroup $\langle\bar W\rangle$ is normal in $K=\langle\bar W,\bar r_n\rangle$ and $[K : \langle\bar W \rangle] \leqslant 2$. % (r_n<W>)^2 = r_n^2<W> = <W>
    Let $t$ be a number of $\langle \bar W \rangle$ orbits. Since $t$ does not exceed $[K : \langle\bar W \rangle]$ and $b$ is odd, the only possibility is $t = 1$, hence, $\langle\bar W \rangle$ is transitive on $\Delta$, therefore, $\bar W$ is a $b$-cycle. Let us enumerate the blocks such that $W(\mathcal{B}_i) = \mathcal{B}_{i+1}$.
    Since $r_kr_nr_m=P^s$ and $s$ is odd, we have $\bar r_k\bar r_n\bar r_m=\bar P$. Hence $\bar r_k\bar r_n=\bar P\bar r_m$ and, taking inverses, $\bar P\bar r_k=\bar r_m\bar r_n$. It follows that we get:
    \[
    \bar r_k\bar W\bar r_k = (\bar r_k\bar r_n)(\bar P\bar r_k) = (\bar P\bar r_m)(\bar r_m\bar r_n) = \bar P\bar r_n = \bar W^{-1}.
    % P^2 = 1, r_a r_n r_b = P^s = P => r_a r_n = P r_b, P r_a = r_b r_n
    \]
    Hence, $r_k (\mathcal{B}_i) = \mathcal{B}_{j-i}$ for $\mathcal{B}_j = r_k(\mathcal{B}_0)$. In other words in cyclic coordinates $r_k$ acts as
    $i\mapsto j-i$ for some $j$, so it has a unique fixed block because $b$ is odd. But $r_k$ fixes $n-1,n$, which lie in distinct blocks, a contradiction. Hence, $R\subseteq \mathcal{B}$. Thus, if a block $\mathcal{B}$ intersects both $C$ and $R$ then it contains the entirety of $R$. We now show that such a block must coincide with the entire set $\{1, 2, \dots, n\}$. Indeed, if $n \in R \subseteq \mathcal{B}$ and both $r_k$ and $r_m$ fix $n$ then we have $r_k(\mathcal{B}) = \mathcal{B}$ and $r_m(\mathcal{B}) = \mathcal{B}$. Since $k = c + s > c \in R \subseteq \mathcal{B}$ we have $k \in R \subset \mathcal{B}$ so $1 = r_k(k) \in \mathcal{B}$.
    But $r_n(1) = n \in \mathcal{B}$ which gives $r_n(\mathcal{B})=\mathcal{B}$. %If a permutation $g \in G$ fixes a point $x$, then it preserves the block containing $x$.
    Transitivity gives $\mathcal{B}= \{1, 2, \dots, n\}$.

    %In every block system other than the one-block system $\{\Omega\}$, the set $C$ is a union of blocks.
    Let $\Delta$ be a block system other than the one-block system $\{\Omega\}$. By the preceding argument, no block of $\Delta$ can intersect both $C$ and $R$, since any such block would necessarily coincide with $\Omega$. As $\Omega=C\sqcup R$, every block of $\Delta$ is contained entirely in either $C$ or $R$ and, hence, $C$ is a union of blocks of $\Delta$.
    For $0\leqslant j<l$, we put $C_j=\{j+1,\ldots,j+c\}$. The following two identities:
    \begin{align*}
        r_n r_m(C_j) &= C_{j+s}, \quad 0\leqslant j<l-s;\\
        r_k r_n(C_j) &= C_{j+s-l}, \quad l-s\leqslant j<l,
    \end{align*}
    and $\gcd(s,l)=1$ show that every $C_j$ is a union of blocks of the same system. Hence $C_0\setminus C_1=\{1\}$ is such a union, forcing all blocks to be singletons. %Roughly speaking, the group acts as a dihedral group on the blocks, which leads to a contradiction.

    Assume condition (1). We have $s=k+1$, $n$ odd, $\gcd(s,n+1)=1$, and $s\nmid n$. Coprimality with the even number $n+1$ makes $s$ odd. Hence, $k=s-1$ and $m=n-s$ are even, $s\geqslant5$ and $2s<n+1$. By the proof of Proposition~\ref{lem:c_eq_minus1_lemma}, we have that
	\[
	q=r_k r_n r_m=([s],[2s],\ldots,[ns])
	\]
	is an $n$-cycle, where brackets denote nonzero representatives modulo $n+1$.
	Since the two factors in
	\[
	q r_n=r_k (r_n r_m r_n)
	\]
	have respective supports $\{1,\ldots,s-1\}$ and $\{s+1,\ldots,n\}$ then $q r_n$ is an involution and $\langle q,r_n\rangle$ is dihedral. Suppose that $H$ has a nontrivial block system with $b$ blocks of size $a$. Then $n=ba$, both $b,a>1$ are odd and the blocks are the orbits of $q^b$, namely, we have:
	\[
	\mathcal{B}_i=\{[(i+jb)s] \,:\, 0 \leqslant j<a\},\qquad 1\leqslant i\leqslant b.
	\]
    With indices modulo $b$, we have:
	\[
	q(\mathcal{B}_i)=\mathcal{B}_{i+1},\qquad
	r_n(\mathcal{B}_i)=\mathcal{B}_{1-i},\qquad
	q r_n(\mathcal{B}_i)=\mathcal{B}_{2-i}.
	\]
	Thus, the reflection $q r_n$ fixes exactly $\mathcal{B}_1$, the block containing $s$. Any block meeting both $\{1,\ldots,s-1\}$ and its complement is fixed by both $r_k$ and $r_n r_m r_n$ and, therefore, it equals $\mathcal{B}_1$.

    Now suppose $r_k$ fixes every block. Consider a subgroup $H = \langle r_n, r_m \rangle < H$. $H$ acts transitively on blocks and since $r_n r_m$ and $q = r_k r_n r_m$ inducing the same $b$-cycle, $H$ is dihedral. Write $n=hs+r$, where $0<r<s$. Let us put:
	\[
	h_t=
	\begin{cases}
		h+1, & 1 \leqslant t \leqslant r;\\
		h,   & r < t \leqslant s;
	\end{cases},
	\qquad
	\alpha(t)=
	\begin{cases}
		r+1-t,   & 1 \leqslant t \leqslant r;\\
		s+r+1-t, & r < t \leqslant s.
	\end{cases}
	\]
   	The permutation $r_n r_m$ sends $t+js$ to $t+(j+1)s$ for $j<h_t-1$, and sends $t+(h_t-1)s$ to $\alpha(t)$. Since $\alpha$ is an involution preserving $h_t$, the complete cycle list of $r_n r_m$ is as follows:
    \begin{enumerate}
         \item For each $t<\alpha(t)$ we have $(t,t+s,\ldots,t+(h_t-1)s, \alpha(t),\alpha(t)+s,\ldots,\alpha(t)+(h_t-1)s)$ of length $2h_t$.
         \item For each $t=\alpha(t)$ we have $(t,t+s,\ldots,t+(h_t-1)s)$ of length $h_t$.
         % This is exactly the same as the operation on columns from Theorem 3. I think we should find an elegant way to unify these approaches—perhaps by moving the decompositions of the products $r_i r_j$ into separate lemmas.
    \end{enumerate}
    Thus, we have the following decomposition:
    \[
		r_n r_m =
		\prod_{\substack{1\leqslant t\leqslant s\\t<\alpha(t)}}
		\bigl(t,t+s,\ldots,t+(h_t-1)s,\alpha(t),\alpha(t)+s,\ldots,
		\alpha(t)+(h_t-1)s
		\bigr)\\
		\prod_{\substack{1\leqslant t\leqslant s\\\alpha(t)=t}}
		\bigl(
		t,t+s,\ldots,t+(h_t-1)s
		\bigr).
	\]
    Both lengths must be divisible by the odd number $b$, so $b\mid h$ and $b\mid h+1$, a contradiction.

    So, there is a block $\mathcal{B}_i$ moved by $r_k$. Such a block contains no fixed point of $r_k$, so $\mathcal B_i\subseteq\{1,\ldots,s-1\}$.
    List its points in the order $B_i = \{x_0, x_1, \dots x_{k-1}\}$, where $x_j = [(i+jb)s]$. %and $x_{j+1} = q^{m}(x_j)$.
    We have:
    \[
    x_{j+1} - x_{j} \equiv bs \pmod{n+1},
    \]
    but $|x_{j+1} - x_{j}| \leqslant s-2 \leqslant s \leqslant (n+1)/2$, so all $x_{j+1} - x_{j}$ are equal, say $x_{j+1} - x_{j} = d$, thus, $x_j = x_0 + dj$. Hence, $(a-1)|d| \leqslant s-2 < s$, $ad \equiv abs \equiv ns \equiv -s \pmod{n+1}$ and $a|d| = (a-1)|d| + |d| < 2s < n+1$, which implies $ad \in \{-s, n+1-s\}$. Therefore, the block containing $s$ is as follows:
	\[
	\mathcal{B}_1= \{[s+jd]\;:\; j = 0, \dots, a-1\} =
    \begin{cases}
	\{s/a, 2s/a, \ldots, s\},  & ad=-s; \\
	\{s, s+d, \ldots, n+1-d\}, & ad=n+1-s.
	\end{cases}
	\]
	In either case it is the progression $s,s+d,\ldots,s+(a-1)d$ without reduction modulo $n+1$. 	

    Every other block has the same difference $d$ modulo $n+1$. A reduction modulo $n+1$ between successive terms would give a point smaller than $|d| < s$ and a point greater than $n+1-|d| > s$. That block would then equal $\mathcal{B}_1$, a contradiction.
    Hence every block is an arithmetic progression with difference $d$ in $\{1, \ldots, n\}$. Each residue class modulo $|d|$ is a union of blocks. Their sizes differ by at most one and are divisible by $a>1$, so they are equal and $a|d|\mid n$.
    But $a|d|$ equals either $s$, contrary to $s\nmid n$, or $n+1-s$, which lies strictly between $n/2$ and $n$. This contradiction proves that $H$ is primitive.
\end{proof}

From Theorem~\ref{thm:criteria}, there are many consequences that follow if we include an odd permutation since it guarantees $\Sym_n$. To help see these consequences better, the following is an alternative formulation.

\begin{theorem}[Alternative Version of Theorem~\ref{thm:criteria}]
    \label{thm:main2}
        Let $1 < k < m < n$ and $H=\langle r_k,r_m,r_n\rangle$. Then $H=\Sym_n$ if and only if the following conditions hold.
    \begin{enumerate}
     \item \label{cond:1} $k + m \geqslant  n-1$ if $n$ is odd.
     \item \label{cond:2} $k + m \geqslant n$ if $n$ is even.
     \item \label{cond:3} If $m-k$ is even, then $n$ is odd and $m$ is even.
     \item \label{cond:4} At least one of $r_k,r_m,r_n$ must be an odd permutation.
     \item \label{cond:5} $\gcd(n-k, m-k) = 1$.
     \item \label{cond:6} If $k+m= n-1$ then $(n-m) \nmid n$.
\end{enumerate}
\end{theorem}
\begin{proof}
    Let $c = k + m - n$, $l = n - c = 2n - k - m$, and $s = n - m = k - c$. Suppose $c = -1$, $n$ is odd, $\gcd(k+1, n+1) = 1$ and $k+1 \nmid n$. We have the following:
    \begin{itemize}
        \item Since $c = -1$, we have $k+m = n-1$ which covers Conditions~\ref{cond:1},~\ref{cond:2}.
        \item  We know that $k+m = n-1$ which is even by hypothesis. Thus, $m-k$ is even. Since $l = n+1$ is even and $\gcd(s,l) = 1$ then $s$ is odd so $m$ is even. Thus, we get Condition~\ref{cond:3}.
        \item  Since $k+m = n-1$ then $s = n-m = k+1$ and $l = n+1$ so using the fact that
    \[\gcd(n-k, m-k) = \gcd(s, m-k) = \gcd(s, l)\] we have
    \[\gcd(s,l) = \gcd(n-k, n-m) = 1\] which gives Condition~\ref{cond:5}.
        \item Since $n-m = k+1 \nmid n$, then we get Condition~\ref{cond:6}.
    \end{itemize}

    Suppose $c \geqslant 0$, $\gcd(s,l) = 1$ and at least one of $n,c$ are odd. We have the following:
    \begin{itemize}
        \item Since $k+m = n+c \geqslant n$ then we have covered Conditions~\ref{cond:1},~\ref{cond:2}. We also vacuously get Condition~\ref{cond:6}.
        \item If $m-k$ is odd then we get Condition~\ref{cond:3} vacuously. If $m-k$ is even then $n+c$ is even so $n$ and $c$ are both odd since one of $n,c$ is odd. Thus, $l=n-c$ is even so $s=n-m$ is odd and, hence, $m$ is even. This gives us Condition~\ref{cond:3}.
        \item Using
         \[\gcd(n-k, m-k) = \gcd(s, m-k) = \gcd(s, l)\] again, we get Condition~\ref{cond:5}.
    \end{itemize}

    For the other direction, suppose Conditions~\ref{cond:1},~\ref{cond:2},~\ref{cond:3},~\ref{cond:5},~\ref{cond:6} hold. Suppose $c = -1$. Then we have the following.
    \begin{itemize}
        \item Condition~\ref{cond:2} forces $n$ to be odd.
        \item Since $k+m=n-1$ then $s=k+1$ and $l=n+1$. Thus, using Condition~\ref{cond:5} we have:
         \[\gcd(n-k, m-k) = \gcd(s, m-k) = \gcd(s, l).\] Then we get $\gcd(k+1, n+1) = 1$. Condition~\ref{cond:6} gives $n-m \nmid n$ so $k+1 \nmid n$.
    \end{itemize}

    Suppose $c \geqslant 0$. Then we have the following.
    \begin{itemize}
        \item We have seen before that Condition~\ref{cond:5} implies $\gcd(s, l) = 1$.
        \item If $m-k$ is odd then $n+c$ is odd so one of $n$ or $c$ is odd. If $m-k$ is even then we know that $n$ is odd by Condition~\ref{cond:3}.
    \end{itemize}

    If we add the criteria that one of the generators must be odd then we get that $H = \Sym_n$.
\end{proof}

\begin{corollary}\label{cor:4}
      If $\langle r_k, r_m,r_n \rangle = \Sym_n$ then $\langle r_{k+4},r_{m+4},r_{n+4}\rangle=\Sym_{n+4}$.
\end{corollary}
\begin{proof}
Observe that conditions~\eqref{cond:1}, ~\eqref{cond:2},~\eqref{cond:3},~\eqref{cond:4},~\eqref{cond:5} are invariant under shifting by $4$. Furthermore, one can see that unless
\[(k+4) + (m+4) = (n+4) - 1\] then condition~\eqref{cond:6} is also invariant under shifting by $4$.

It remains to deal with the case where $(m+4) + (k+4) = (n+4) - 1$ or $k+m = n-5$. Note that this is not possible since $k+m \geqslant n-1$ via conditions~\eqref{cond:1},~\eqref{cond:2}.
\end{proof}

\begin{corollary}
\label{cor:+2}
    For any $n \equiv 0, 1 \pmod{4}$, if $\langle r_k, r_m,r_n \rangle = \Sym_n$ then $\langle r_{k+2},r_{m+2},r_{n+2}\rangle=\Sym_{n+2}$.
\end{corollary}
\begin{proof}
    Observe that conditions~\eqref{cond:1}, ~\eqref{cond:2},~\eqref{cond:3},~\eqref{cond:4},~\eqref{cond:5} are invariant under shifting by $2$ for $n \equiv 0,1 \pmod{4}$. Furthermore, one can see that unless
    \[(k+2) + (m+2) = (n+2) - 1\] then condition~\eqref{cond:6} is also invariant under shifting by $2$.

    It remains to deal with the case where $(k+2) + (m+2) = (n+2) - 1$ or $k+m = n-3$. Note that this is not possible since $k+m \geqslant n-1$ via conditions~\eqref{cond:1},~\eqref{cond:2}.
\end{proof}

% Another corollary is a proof of~\cite[Conjecture 4]{BGKMN25}.

% \begin{corollary}
% \label{cor:2}
%     If $n$ is even and $a+b<n$ then $\langle r_a, r_b,r_n \rangle =\Sym_n$. Moreover, if $n$ is odd and $a+b<n-1$ then $\langle r_a, r_b,r_n \rangle < \Sym_n$.
% \end{corollary}
% \begin{proof}
%     This follows from conditions~\eqref{cond:1} and~ \eqref{cond:2}.
% \end{proof}

Note that Corollary~\ref{cor:4} and Corollary~\ref{cor:+2} are shifts by $4$ and $2$, respectively. Since shifting by $4$ works for any set of three prefix reversals that generates $\Sym_n$ then it remains to look at shifting by $1,2,3$. We generalize Corollary~\ref{cor:4} and Corollary~\ref{cor:+2} to include the necessary conditions such that if $\langle r_k, r_m,r_n \rangle = \Sym_n$ then $\langle r_{k +j}, r_{m + j},r_{n + j}\rangle = \Sym_{n + j}$ for $1 \leqslant j \leqslant 4$.

\begin{proposition}
    Suppose $\langle r_k, r_m,r_n \rangle = \Sym_n$. Then $\langle r_{k +j}, r_{m + j},r_{n + j}\rangle = \Sym_{n + j}$ for $1 \leqslant j \leqslant 4$ if and only if in the following cases:
    \begin{enumerate}
        \item Suppose $j = 1$. Then $m-k$ is odd and if one of $k,m$ is $3$ modulo 4 and the other is $0$ modulo 4 then $n \equiv 1,2 \pmod{4}$.
        \item Suppose $j = 2$. Then at least one of $r_k, r_m, r_{n}$ are even.
        \item Suppose $j = 3$. Then $m-k$ is odd and if one of $k,m$ is $2$ modulo 4 and the other is $1$ modulo 4 then $n \equiv 0,3 \pmod{4}$.
        \item Suppose $j = 4$. Then no additional conditions are needed.
    \end{enumerate}
\end{proposition}
\begin{proof}
It suffices to show shifts when $1 \leqslant j \leqslant 4$ since in Corollary~\ref{cor:4} we showed that shifting by $4$ always works. Note that conditions~\eqref{cond:1},~\eqref{cond:2},~\eqref{cond:5} are all invariant under any shift $j$ where $1 \leqslant j$. Furthermore, since we can assume conditions~\eqref{cond:1} and~\eqref{cond:2} then we have that condition~\eqref{cond:6} is invariant under any shift $j$ as well since
\[(k+j) + (m+j) = n+j - 1 \implies k+m = n-j -1\] but $k+m \geqslant n-1$. For condition~\eqref{cond:3}, it is invariant when $j$ is even but not when $j$ is odd. Thus, if $j$ is odd then $m-k$ cannot be even. The remaining obstruction is condition~\eqref{cond:4} in Theorem~\ref{thm:main2}.

We can assume that all conditions besides condition~\eqref{cond:4} hold. Consider an arbitrary prefix reversal $r_t$. Note that the parity of $r_t$ is given by the parity $\floor{t/2}$. Thus, for $r_{t+j}$ to be odd, we need $\floor{(t+j)/2}$ to be odd. This only occurs if and only if $t+j \equiv 2,3 \pmod{4}$. Let $(x,y,z)$ be the triple that gives $n,m,k$ modulo $4$ respectively. We have the following cases.

\emph{Case 1:} Suppose $j = 1$. Then, since $m-k$ is odd we have $y-z \equiv 1 \pmod{2}$. The only case where both $y+1, z+1$ are not $2$ or $3$ modulo $4$ is when one is $3 \pmod{4}$ and the other is $0 \pmod{4}$. In this case, as long as $n \equiv 1,2 \pmod{4}$ then one of the values in the triple $(x+1,y+1,z+1)$ is $2,3$ modulo $4$. Therefore, if $j = 1$ then this shift makes condition~\eqref{cond:4} invariant if $m-k$ is odd and if one of $k,m$ is $3$ modulo 4 and the other is $0$ modulo 4 then $n \equiv 1,2 \pmod{4}$.

\emph{Case 2:} Suppose $j = 2$. Then, note that shifting by $2$ swaps the parity of the prefix reversal. Thus, as long as one of the values in the triple $(x,y,z)$ is $0$ or $1$ then shifting by $2$ makes condition~\eqref{cond:4} invariant. In other words, one of the prefix reversals must be even.

\emph{Case 3:} Suppose $j = 3$. Then, since $m-k$ is odd we have $y-z \equiv 1 \pmod{2}$. The only case where both $y+3, z+3$ are not $2$ or $3$ modulo $4$ is when one is $2 \pmod{4}$ and the other is $1 \pmod{4}$. In this case, as long as $n \equiv 0,3 \pmod{4}$ then one of the values in the triple $(x+3, y+3, z+3)$ is $2,3$ modulo $4$. Therefore, if $c = 3$ then this shift makes condition~\eqref{cond:4} invariant if $m-k$ is odd and if one of $k,m$ is $2$ modulo 4 and the other is $1$ modulo 4 then $n \equiv 0,3 \pmod{4}$.

\emph{Case 4:} If we shift by $4$ then $r_t$ and $r_{t+4}$ are the same parity so condition~\eqref{cond:4} is always invariant.
\end{proof}

Another corollary is a corrected version of~\cite[Conjecture 1]{BGKMN25}.
\begin{corollary}\label{thm:conjecture_1}
	\[
	f(n) = \begin{cases}
		\dfrac{3}{4\pi^{2}} n^{2} + O(n \log n), & n \equiv 0 \pmod{4}, \\[8pt]
		\dfrac{9}{8\pi^{2}} n^{2} + O(n \log n), & n \equiv 1 \pmod{4}, \\[8pt]
		\dfrac{1}{\pi^{2}} n^{2} + O(n \log n), & n \equiv 2 \pmod{4}, \\[8pt]
		\dfrac{3}{2\pi^{2}} n^{2} + O(n \log n), & n \equiv 3 \pmod{4}.
	\end{cases}
	\]
\end{corollary}
 \begin{proof}
  Put $a=n-k$ and $b=n-m$. By Theorem~\ref{thm:main2}, up to an error of $O(n)$ arising from the boundary $k+m=n-1$, it suffices to count pairs $(a,b)$ satisfying $1 \leqslant b < a$, $a+b\leqslant n$ and $\gcd(a,b) = 1$ together with the parity conditions of the theorem.

  Let $\mathcal{R}_n$ be the set of admissible residue pairs $(a\bmod 4,b\bmod 4)$. If $n$ is even then $a$ and $b$ must have different parity, whereas if $n$ is odd, at least one of them must be odd. Furthermore, if $n\equiv 0,1\pmod{4}$ we must exclude the pairs for which both $a$ and $b$ belong to $\{n,n-1\}$ modulo $4$, since in this case all three generators are even permutations. Consequently,
\[
    |\mathcal{R}_n|=
        \begin{cases}
            8-2=6, & n\equiv 0\pmod{4};\\
            12-3=9, & n\equiv 1\pmod{4};\\
            8, & n\equiv 2\pmod{4};\\
            12, & n\equiv 3\pmod{4}.
        \end{cases}
\]

For each $(u,v)\in\mathcal{R}_n$, let $N_{u,v}(n)$ denote the number of coprime pairs $(a,b)$ in the triangular region above that satisfy $(a,b)\equiv(u,v)\pmod 4$. Since at least one of $u$ and $v$ is odd then $\gcd(a,b)$ is odd. By M\"obius inversion, we have:
\begin{align*}
   N_{u,v}(n)
        &=\sum_{\substack{d\leqslant n\\ d\text{ odd}}}
        \mu(d)
        \sum_{\substack{
            1\leqslant y<x,\ x+y\leqslant n/d\\
            (x,y)\equiv d^{-1}(u,v)\pmod{4}}}1\\
        &=\sum_{\substack{d\leqslant n\\ d\text{ odd}}}
        \mu(d)\left(
            \frac{n^2}{64d^2}
            +O\left(\frac{n}{d}+1\right)
        \right)\\
        &=\frac{n^2}{64}
        \sum_{\substack{d\geqslant 1\\ d\text{ odd}}}
        \frac{\mu(d)}{d^2}+O(n\log n).
\end{align*}
Here $d^{-1}$ denotes the inverse of $d$ modulo $4$, and the second
equality follows from the area of the triangular region and the density
$1/16$ of each residue class modulo $4$.

Since
\[
    \sum_{\substack{d\geqslant 1\\ d\ \text{odd}}} \frac{\mu(d)}{d^2}
    = \prod_{p>2}\left(1-\frac{1}{p^2}\right)
    = \frac{4}{3\zeta(2)}
    = \frac{8}{\pi^2},
\]
we obtain
\[
    N_{u,v}(n)=\frac{n^2}{8\pi^2}+O(n\log n).
\]
Summing over all admissible residue pairs yields
\[
    f(n)=\frac{|\mathcal{R}_n|}{8\pi^2}\,n^2+O(n\log n),
\]
which gives the desired asymptotic formulas.
 \end{proof}

Another consequence of Theorem~\ref{thm:main2} is that if we fix one or two of the prefix reversals, then in theory, we can calculate the number of possibilities that the remaining prefix reversal can be. If we let the generating set be a triple $(k,m,n)$ then we can replace condition~\eqref{cond:4} with one of $k,m,n$ must be $2$ or $3$ modulo $4$. Note, the closed form formulas are extremely tedious and not very clean, so we do not include them in this paper. However, if we include a couple of conditions such as $n$ is prime and $3$ modulo $4$ then we can obtain some nicer closed form formulas.

\subsection{An extremal number of generating reversals}

\begin{lemma}\label{lem:Sn_prime}
    If $n$ is prime and $H\leqslant  \Sym_n$ is transitive then $H$ is primitive.
\end{lemma}
\begin{proof}
    Since $H$ is transitive and $\mathcal{B}$ is a block then all translates of $\mathcal{B}$ are also blocks and form a partition of $n$. So, $|\mathcal{B}|$ divides $n$, and hence $|\mathcal{B}|=1$ or $|\mathcal{B}|=n$.
\end{proof}

\begin{lemma}\label{lem:large_n_prime}
    There are infinitely many primes $n\equiv3\pmod4$ satisfying $\gcd(n-k,a)=1$ for every $a\in\mathcal{L}_k$ where
\begin{equation*}\label{eq:lk}
    \mathcal{L}_k=
    \begin{cases}
        \{1,2,3,\ldots,k+1\},&\text{if $k$ is even;}\\
        \{1,3,5,\ldots,k\},&\text{if $k$ is odd.}
    \end{cases}
    \end{equation*}
\end{lemma}
\begin{proof}
To prove the claim, notice that it is sufficient to show that if $p$ is a prime that divides some $i\in\mathcal{L}_k$ then $p\nmid(n-k)$ or $p\not\equiv k\pmod p$. Notice that if $p=2$ then either (i) $k$ is even, and so $n\equiv3\pmod4$ gives that $n$ is odd. This means that $n-k$ is also odd. Similarly, (ii) if $k$ is odd then every $i\in\mathcal{L}_k$ is also odd, and so $p\nmid i$. Thus, only need to concern ourselves with odd primes $p$. Let
\[
\mathcal{P}_k=\{p:\text{$p$ is prime and $p\mid i$ for some $i\in\mathcal{L}_k$}\}.
\] Since $p\geqslant 3$, for each $p\in\mathcal{P}_k$, we can select $i_p\in(\mathbb{Z}/p\mathbb{Z})^\times$ such that $i_p\not\equiv k\pmod p$. For example, we can select $i_p= 2$ if $k\equiv1\pmod p$ and $i_p= 1$ if $k\not\equiv1\pmod p$. Since $p\geqslant 3$ is odd then 1 and 2 are non-zero modulo $p$. Further, since the elements of $\{4,p:p\in\mathcal{P}_k\}$ are pairwise co-primes, the Chinese Remainder Theorem guarantees the existence of an integer $I_k$ satisfying the following conditions:
\begin{align*}
    I_k&\equiv3\pmod4;\\
    I_k&\equiv i_p\pmod{M_k} \text{ for every $p\in\mathcal{P}_k$},
\end{align*} where $M_k=4\times\prod_{p\in\mathcal{P}_k}i_p$. Notice that $\gcd(I_k,M_k)=1$ by construction. Indeed, since $I_k\equiv3\pmod4$ then $I_k$ is odd and by construction we have $i_p\in(\mathbb{Z}/p\mathbb{Z})^\times$. By Dirichlet's Theorem on infinite primes in arithmetic progressions, there are infinitely many primes in the sequence $(A+tM)_{t\geqslant 0}$. In particular, we can select an arbitrarily large prime number $n\equiv A\pmod{M_k}$. For such an $n$, we have $n\equiv 3\pmod 4$, $n\equiv I_k\equiv i_p$, and $i_p\not\equiv k\pmod p$ for each $p\in\mathcal{P}_k$. Thus, $p\nmid (n-k)$ for all $p\in\mathcal{P}_k$.
\end{proof}

Now we prove the following extremal result.

\begin{theorem}{(See\cite[Conjecture 5]{BGKMN25})}  Let $F_k(n)=\{m : k<m<n,\langle r_n,r_m,r_k\rangle=\Sym_n\}$. Then we have:
\[\max_{n>k+1}|F_k(n)|= \begin{cases}
    k+1, &\text{ if $k$ is even};\\
 \frac{k+1}{2}, &\text{ if $k$ is odd}.
 \end{cases}
 \]
\end{theorem}
\begin{proof}
    It is enough to prove
%     Recall~\cite[Conjecture 5]{BGKMN25}. Let
% \[F_k(n)=\{m : k<m<n,\langle r_n,r_m,r_k\rangle=\Sym_n\},
% \]
%then
\[\max_{n>k+1}|F_k(n)|\geqslant \begin{cases}
    k+1, &\text{ if $k$ is even};\\
 \frac{k+1}{2}, &\text{ if $k$ is odd},
\end{cases}
\] since Corollary~\ref{cor:upper_bound} proves the lower bound.

Recall the sets:
\begin{equation}\label{eq:lk}
    \mathcal{L}_k=
    \begin{cases}
        \{1,2,3,\ldots,k+1\},&\text{ if $k$ is even};\\
        \{1,3,5,\ldots,k\},&\text{ if $k$ is odd,}
    \end{cases}
\end{equation} with cardinalities as follows:
\[|\mathcal{L}_k|=\begin{cases}
    k+1. &\text{if $k$ is even;}\\
 \frac{k+1}{2}, &\text{if $k$ is odd.}
\end{cases}
\]
 By Lemma~\ref{lem:large_n_prime}, we can find a prime $n$ arbitrarily large so that $n\equiv3\pmod4$ and $\gcd(n-k,a)=1$ for all $a\in\mathcal{L}_k$. Let us fix $l\in\mathcal{L}_k$ and consider $H=\langle r_n,r_{n-l},r_k\rangle$.

 We now show that $H$ is transitive. Notice that if $i>l$ then $n+1-i\leqslant n-l$ and, hence, $r_{n-l}r_n(i)=i-l$. Similarly, $(r_{n-l}r_n)^2(i)=i-2l$ and, in general, if $i=s+ql$ with $1\leqslant s\leqslant l$ then we have:
 \[
(r_{n-l}r_n)^t(i)=i-tl\text{, with $1\leqslant t\leqslant q$}.
 \] Therefore, $s$ is in the orbit of $i$ under the action of $H$, as are any elements of the form $s+tl\leqslant n$ for some $t$. Notice that $s$ is the smallest positive integer in the residue class modulo $l$ (so that if $l\mid i$ then $s=l$ and not $s=0$). Furthermore, notice that if $l\leqslant k$ then the residue class modulo $l$ is a subset in $\{1,\ldots,k\}$. Thus, $r_nr_k(s)=s+(n-k)\pmod l$. Since $\gcd(n-k,l)=1$ then the map $s\mapsto s+(n-k)\pmod l$ is transitive, which implies that $H$ is also transitive.

 The only unaccounted possible value of $l\in\mathcal{L}_k$ is $l=k+1$ if $k$ is even. As before, if $1\leqslant  s\leqslant  l-1$ then $r_k(s)=k+1-s=l-s\equiv-s\pmod l$. Similarly, if $r_k(l)=l\equiv-l\pmod l$. Therefore, if $l=k+1$ then $r_k(s)\equiv-s\pmod l$ for $1\leqslant s\leqslant l$. Moreover, notice that $r_n(s)=n+1-s\equiv -s+(n-k)\pmod l$ since $l=k+1$ gives that $n-k=n-(l-1)\equiv n+1\pmod l$. Hence, for $1\leqslant s\leqslant l$, we have $r_nr_k(s)\equiv r_n(-s)\equiv s+(n-k)\pmod l$. Like before, since $\gcd(n-k,l)=1$ then the map $s\mapsto s+(n-k)$ is transitive. In particular, for the zero-class modulo $l$, we get $l,l+(n-k),\ldots,l+(l-1)(n-k)\pmod l$, which is all residue classes modulo $l$ since $n-k$ and $l$ are co-prime.  This, $H$ is also transitive in the case $l=k+1$ as well.

  Now, since $H$ is transitive, Lemma~\ref{lem:Sn_prime} gives that $H$ is primitive, and Theorem~\ref{thm:prim_theorem} gives that $H\in\{\Alt_n,\Sym_n\}$. Since by construction, $n\equiv3\pmod 4$ then $\mathrm{sgn}(r_n)=-1$ and, hence, $H=\Sym_n$.

 Thus, for every $l\in\mathcal{L}_k$, we have $H=\Sym_n$ and, therefore, $|F_k(n)|\geqslant |\mathcal{L}_k|$ as desired.

  %We recall the following application of Babai's Minimal Degree Theorem~\cite[Theorem 6.14]{Babai81}: If $G\leqslant \text{Sym}_n$ and does not contain $\Alt_n$, then
 % \[
 % \mu(G)> \frac{\sqrt n-1}{2}.
 % \] Here, $\mu(G)$ denotes \emph{the minimum degree} of $G$, that is, the smallest number of $i\in \Omega$ with $g(i)\neq i$ for any $g\in G$.

 % Since $H$ is transitive, and $r_k$ swaps at most $k$ elements in $\Omega$, it follows that $\mu(H)\leqslant  k$. Since we can select $n$ arbitrary large, we can assume $n>(2k+1)^2$, so that $k\leqslant (\sqrt{n}-1)/2$. If $\Alt_n\not\leqslant H$, this would contradict the inequality $\mu(H)> (\sqrt{n}-1)/2$ given by Babai's theorem, and so $\Alt_n\leqslant H$. So we have that $H$ contains $\Alt_n$. Moreover, since $n\equiv3\pmod4)$, $r_n\in H$ is an odd permutation. Therefore $H=\Sym_n$. Since $m=n-l$ and for any $l\in\mathcal{L}_k$, $H=\Sym_n$, it follows that $|F_k(n)|\geqslant |\mathcal{L}_k|$, as desired.
\end{proof}

\section{Final Remarks}\label{sec:final}
\subsection{Diameter of cubic pancake graphs}
The diameter of a group depends on the generating set. The best exponential upper bound known~\cite{BS88} to hold for the diameter of all Cayley graphs of the symmetric group and the alternating group is $$\exp(\sqrt{n\ln n}(1 + o(1))),$$ where $\exp(x)$ means $e^x$. Except for the function implicit in the $o(1)$ term, this bound is the same as the largest order of elements of the symmetric group~\cite{L11}. The best quasipolynomial upper bound is known as $\exp\left ((\log \log |H|)^{O(1)}\right )$, where $H$ is either the symmetric group or the alternating group~\cite{HS14}.

In~\cite{BS03}, it is shown that the cubic pancake graph with the generating set $\{ r_{\lfloor \frac{n}{2}\rfloor}, r_{\lceil \frac{n}{2}\rceil}, r_n\}$, known as the triad network $Triad_n$ of dimension $n$, where $n\geqslant 5$ is odd and $n \not \equiv 1 \pmod{8}$, has better asymptotic diameter $\Theta(n \log n)$ than other cubic pancake graphs generated by Bass--Sudborough triples, or than the shuffle-exchange permutation network.

A future area of research is the study of the diameter of connected cubic pancake graphs.

\subsection{Generating $\Sym_n$ with more than threee prefix reversals}
Another potential area of future research is generalizing the arithmetic criteria for generating sets to an arbitrary amount of prefix reversals. It turns out that the condition that one of the prefix reversals must contain $r_n$ is necessary and sufficient if we have at least $\floor{n/2} + 1$ prefix reversals.

\begin{proposition}\label{prop:floor{n/2}+1}
    Let $n\geqslant  3$ and let $S$ be a set of $\floor{n/2} + 1$ distinct prefix reversals that contains $r_n$. Then $\langle S\rangle =\Sym_n$. Moreover, the $\floor{n/2} + 1$ bound is sharp.
\end{proposition}
\begin{proof}
    We prove by induction on $n$. The cases $n = 3,4$ are immediate. Suppose $n\geqslant 5$ and that the result holds for smaller values of $n$. Consider a set $S$ of $\floor{n/2} + 1$ prefix reversals that contains $r_n$ and let $r_{n'}$ be the prefix reversal with the second largest index.

    Since $S\setminus\{r_n\}$ contains $\floor{n/2}$ distinct prefix reversals with indices at most $n'$, it follows that
    \[
    n'\geqslant \floor{\frac{n}{2}}+1>\frac{n}{2}.
    \]

    First, let us suppose that either $n$ is even, or $n$ is odd and $n'\leqslant n-2$. In either of these two cases, it follows that $\floor{n/2}\geqslant \floor{n'/2}+1$. By induction hypothesis, the subgroup generated by $S\setminus\{r_n\}$ contains a copy of $\Sym_{n'}$ acting on the first $n'$ positions. Conjugating this subgroup by $r_n$ gives another copy of $\Sym_{n'}$ acting on the last $n'$ positions. Further, since $n'>n/2$ then the support of these two copies of $\Sym_{n'}$ overlap, and therefore $\langle S\rangle=\Sym_n$.

  In the case where $n$ is odd and $n' = n-1$, we see that $r_nr_{n-1}=(1\;2\;\cdots\;n)$ and since $n$ is odd, Proposition~\ref{thm:n-cycle} gives that $\langle S\rangle \in\{\Alt_n,\Sym_n\}$. Therefore, we need only establish that $S$ contains an odd permutation. Since $n$ is odd then $n\equiv 1,3\pmod 4$. Since $\mathrm{sgn}(r_i)=(-1)^{\floor{i/2}}$, if $n\equiv3\pmod4$ then $r_n$ is odd. Additionally, if $n=4t+1$ for integer $t$ then the set $\{r_2,\ldots,r_n\}$ contains exactly $2t=(n-1)/2$ even permutations. Since $|S|=2t+1$ then $S$ must contain an odd permutation in this case as well. Therefore, $\langle S\rangle =\Sym_n$.

To show that the $\floor{n/2}+1$ bound is sharp, if $n$ is even, we can take the set $S_1=\{r_3,\ldots, r_{n-1},r_n\}$. In this case, the sets
\[
\mathcal{B}_1=\{1,3,\ldots,n-1\}\qquad\text{ and }\qquad\mathcal{B}_2=\{2,4,\ldots, n\}
\]
are non-trivial blocks. Indeed, the odd-indexed prefix reversals preserve the blocks while $r_n$ swaps them. Therefore, $\langle S_1\rangle <\Sym_n$.

Similarly, if $n$ is odd, we can take the same set $S_1=\{r_3,\ldots, r_{n-1},r_n\}$. In this case, we consider the following sets:
\[
\mathcal{B}_3=\{1,3,\ldots,n\}\qquad\text{ and }\qquad\mathcal{B}_4=\{2,4,\ldots, n-1\}
.\] These sets are preserved by $S_1$ since it contains all odd-indexed prefix reversals. Thus, $\mathcal{B}_3,\mathcal{B}_4$ are non-trivial blocks and, hence, $\langle S_1\rangle <\Sym_n$ in this case as well.
\end{proof}

The following probabilistic corollary follows immediately. Let $R_{n,d}$ be a random set of $d$ distinct prefix reversals chosen uniformly randomly.

\begin{corollary}\label{cor:floor{n/2}+1}
    Let $n\geqslant 3$ and $d\geqslant\floor{n/2}+1$. Then $\displaystyle{\Pr[\langle R_{n,d}\rangle=\Sym_n]=\frac{d}{n-1}}$.
\end{corollary}
\begin{proof}
    By Proposition~\ref{prop:floor{n/2}+1}, any set containing $d$ different prefix reversals and $r_n$ generates $\Sym_n$. Moreover, containing $r_n$ is necessary for $R_{n,d}$ to generate $\Sym_n$. Therefore, we have:
    \[
    \Pr[\langle R_{n,d}\rangle=\Sym_n]=\Pr[r_n\in R_{n,d}]=\frac{d}{n-1}.
    \]
\end{proof}

A natural question is how small should $d$ be so that we have more than even chances for $R_{n,d}$ to generate $\Sym_n$. Let $d^*$ be such a minimum:
\[
d_n^*=\min_{d}\left\{\mathrm{Pr}[\langle R_{n,d}\rangle=\Sym_n]>\frac{1}{2}\right\}.
\] Then, the following proposition holds.

\begin{corollary}\label{cor:upper bound for d^*}
        For $n\geqslant 3$, $d^*\geqslant\ceil{n/2}$. More specifically,
        \begin{enumerate}
            \item[(i)] If $n$ is odd then $\displaystyle{d^*_n=\frac{n+1}{2}}$.
            \item[(ii)] If $n$ is even then $\displaystyle{\frac{n}{2}\leqslant d^*_n\leqslant\frac{n}{2}+1}$.
        \end{enumerate}
\end{corollary}
\begin{proof}
For $R_{n,d}$ to generate $\Sym_n$, it is necessary that $r_n\in R_{n,d}$. Since $\Pr[d\in R_{n,d}]=d/(n-1)$, it follows that $\Pr[\langle R_{n,d}\rangle=\Sym_n]\leqslant \Pr[r_n\in R_{n,d}]=d/(n-1)$. So if $\Pr[\langle R_{n,d}\rangle=\Sym_n]>1/2$, it follows that $d>(n-1)/2$, from where it follows that $d^*_n\geqslant\ceil{n/2}$.

(i) If $n$ is odd, take $d=(n+1)/2$. By Corollary~\ref{cor:floor{n/2}+1}, $\displaystyle{\Pr[\langle R_{n,d}\rangle=\Sym_n]}=\frac{n+1}{2(n-1)}>\frac{1}{2}$. Thus, $d^*_n=(n+1)/2$.

(ii) Similarly, if $n$ is even and $d=n/2+1$, Corollary~\ref{cor:floor{n/2}+1} gives that $\displaystyle{\Pr[\langle R_{n,d}\rangle=\Sym_n]}=\frac{n/2+1}{n-1}>\frac{1}{2}$. Therefore, $\displaystyle{\frac{n}{2}\leqslant d^*_n\leqslant\frac{n}{2}+1}$.
\end{proof}

The previous corollary establishes that $d^*_n=\ceil{n/2}$ if $n$ is odd, and $d^*\geqslant\ceil{n/2}$ for $n$ even. It turns out that if $n\geqslant12$ then $d^*_n=\ceil{n/2}$ for even $n$ as well.

\begin{proposition}
If $n\geqslant 3$ and odd, $d^*_n=\ceil{n/2}$. Moreover, if $n$ is even and $n\geqslant 10$, then $d^*_n=\ceil{n/2}$.
\end{proposition}
\begin{proof}
    Corollary~\ref{cor:upper bound for d^*} gives the result for odd $n$, so we assume that $n=2q$ for some $q$. Since $r_n\in R_{n,d}$ is a necessary condition for $\langle R_{n,d}\rangle=\Sym_n$, it would be useful to  classify all sets $E$ that contain $r_n$ but do not generate $\Sym_n$.

    So let $r_n\in E$ and $|E|=q$ and $\langle E\rangle<\Sym_n$. As in the proof of Proposition~\ref{prop:floor{n/2}+1}, let $n'$ be the second largest index of prefix reversal in $E$.  Since $|E|=q$, it follows that $n'\geqslant q$. We now proceed by cases on $n'$.

    \noindent\textbf{Case 1: $n'=q$.} In this case, $E$ can only be one set, namely $E=\{r_2,r_3,\ldots, r_q,r_{2q}\}$. In this case, the sets $\mathcal{B}_1=\{1,2,\ldots,q\}$ and $\mathcal{B}_2=\{q+1,q+2,\ldots,2q\}$ form a non-trivial block system and $\langle E\rangle<\Sym_n$.

    \noindent\textbf{Case 2: $q<n'\leqslant 2q-3$.} then we have
        \[\left\lfloor{\frac{n'}{2}}\right\rfloor + 1 \leqslant q -1=|E\setminus\{r_n\}|.\] By Proposition~\ref{prop:floor{n/2}+1}, the prefix reversals in $E\setminus\{r_n\}$ generate a copy of $\Sym_{n'}$. As in the proof of Proposition~\ref{prop:floor{n/2}+1}, we can conjugate by $r_{2q}$ to obtain another copy of $\Sym_{n'}$ in $\langle E\rangle$, and since these two copies of $\Sym_{n'}$ overlap, $\langle E\rangle =\Sym_n$, which is a contradiction.  So in this case, no such non-generating $E$ can exist.

\noindent\textbf{Case 3: $n'= 2q-2$.} In this case~\cite[Theorem 4]{BGKMN25} gives that $E$ can only be $E=\{r_2,r_4,\ldots, r_{2q-2},r_{2q}\}$.

\noindent\textbf{Case 4: $n'= 2q-1$.} In this case~\cite[Theorem 2]{BGKMN25} gives that $E$ can only be $E=\{r_3,r_5,\ldots, r_{2q-1},r_{2q}\}$.

In summary, there can only be three sets with $q$ elements that contain $r_n=r_{2q}$ that do not generate $\Sym_n$. Therefore, we have:
 \begin{align*}
     \Pr[\langle{R_{2q, q} \rangle} = \Sym_{2q}] &= \Pr[r_{2q}\in R_{2q,q}]\left((1-\Pr[\langle R_{2q,q}\rangle <\Sym_n\mid r_n\in R_{2q,q}]\right)=\\&=\frac{q}{2q-1}\left(1 - \frac{3}{\binom{2q - 2}{q-1}} \right).
     \end{align*}

     Therefore, since $2q-1>0$, \begin{align*}\Pr[\langle{R_{2q, q} \rangle}=\Sym_n]>\frac{1}{2}&\iff 2q\left(1 - \frac{3}{\binom{2q - 2}{q-1}}\right) > 2q - 1\\ &\iff 2q - \frac{6q}{\binom{2q - 2}{q-1}} > 2q - 1\\ &\iff  \frac{6q}{\binom{2q - 2}{q-1}} < 1\\
     &\iff {\binom{2q - 2}{q-1}}>6q.
     \end{align*}

It can be verified by induction that the last equality is true for all $q\geqslant5$, from where the result follows. Moreover, the bound $n\geqslant10$ is sharp for even $n$.
\end{proof}

To generalize the arithmetic criterion in Theorem~\ref{thm:main2} and to create more necessary conditions, we first show that condition~\eqref{cond:6} has an alternate formulation.
\begin{lemma}
\label{lem:equivalence}
   Assume conditions~\eqref{cond:1},~\eqref{cond:2},~\eqref{cond:5} in Theorem~\ref{thm:main2} hold. There is a divisor $p$ of $n$ where $1 < p < n$ such that $\bigl(m\leqslant p\text{ or }p\mid m\bigr)$ and $\bigl(k\leqslant p\text{ or }p\mid k \bigr)$
    if and only if $n$ is odd, $k+m = n-1$ and $n-m \mid n$.
\end{lemma}

\begin{proof}
   We first prove the forward direction. Observe that $m > n/2$ and for odd $n$, every divisor $p$ where $1 < p < n$ of $n$ is at most $n/3$ and for even $n$ it is at most $n/2$. Thus, $m > p$ so $p \mid m$. Since $p \mid n$ then $p \mid (n-m)$ so $p \leqslant n-m$. If $a > p$ then $p \mid a$ which contradicts that $\gcd(n-m,m-k) = 1$. Thus, $k \leqslant p \leqslant n-m$. If $n$ is even then $k+m\geqslant n$ so it forces $k = p = n-m$ which implies that $p \mid k$ again. Thus, $n$ is odd. Then $k = n-m$ or $n-m-1$. The case where $k =p = n-m$ is not possible so $k = n-m-1$. This forces $p = n-m$ so $(n-m) \mid n$.

   The converse is true since we can set $n-m = p$ which implies $p \mid n$ and, hence, $p \mid m$. Furthermore, $k = p-1 < p$.
\end{proof}
We can now readily generalize some of the proofs of our arithmetic criterion in the three generator case to the following list of necessary conditions.
\begin{proposition}
\label{prop:generalizednecessary}
    Consider a set of arbitrary prefix reversals $S = \{r_n, r_{a_0}, r_{a_1}, \dots, r_{a_i}\}$ where $a_0 < a_1 < \cdots < a_i$ and $i \geqslant 1$ and let $H = \langle{S\rangle}$. Then if $H = \Sym_n$, the following must hold.
    \begin{enumerate}
        \item \label{cond:general1} $\floor{a_0/2} + \floor{a_1/2} + \cdots + \floor{a_i/2} \geqslant \floor{n/2}$.
        \item \label{cond:general3} There is no divisor $p$ of $n$, where $1 < p < n$, such that $\bigl(a_j \leqslant p\text{ or }p\mid a_j \bigr)$ for all $1 \leqslant j \leqslant i$.
        \item \label{cond:general4} There exists some $a_j$ such that $a_j$ is even.
        \item \label{cond:general5} The indices of the prefix reversals cannot all be the same modulo $x$ where $x \geqslant 2$.
        \item \label{cond:general6} One of the prefix reversals must be an odd permutation.
        \item \label{cond:general7} There exists some $a_j$ such that $\floor{n/2} < a_j < n$.
    \end{enumerate}
\end{proposition}
\begin{proof}
   For~\eqref{cond:general1}, the proof in the three generator case can be easily generalized. For~\eqref{cond:general3}, one can see that if we partition $[n]$ into consecutive intervals of length $p$ then we obtain a non-trivial block system. For~\eqref{cond:general4}, one can see that if all of the $a_j$ were odd, then the block system \[\mathcal{B}_1 = \{1, 3, \dots, n-1\}\,,\,\mathcal{B}_2 = \{2, 4, \dots, n\}\] forms a nontrivial block system. For~\eqref{cond:general5}, if all indices were the same modulo $x$ where $x \geqslant 2$, then the residue class of an element in $[n]$ can only be at most $2$ residue classes. Thus, it remains to check the case where $x = 2$. The indices cannot all be of the same parity so we are done. Note that~\eqref{cond:general6},~\eqref{cond:general7} follow from the five necessary conditions described in~\cite{BS03}.
\end{proof}

Note that computation shows that these conditions are not sufficient, so it remains to obtain a complete characterization of generating sets of an arbitrary amount of prefix reversals.

\section*{Acknowledgements}

All authors contributed equally and are listed alphabetically by their names in English. We declare that this project, in the form it has taken, would not have been possible without each one of us.

Elena V.~Konstantinova thanks the N.N. Krasovskii Institute of Mathematics and Mechanics and Ural Mathematical Center that hosted her visit to Yekaterinburg in $2023$ within the framework of the collaboration between the Ural Mathematical Center and the Mathematical Center in Akademgorodok. She was supported by the Natural Science Foundation of Hebei Province (A2023205045) and the 111 Center (Grant No.D26018). Mikhail Golubyatnikov and  Natalia Maslova are current staff of the Ural Mathematical Center.%, under agreement %No. 075-02-2025-1549 with the Ministry of Science and Higher Education of the Russian Federation.

Part of this work was carried out when Austin Luo was a student in the Indiana University (IU) Bloomington Department of Mathematics Summer 2026 REU program, supported by NSF grant DMS-2447563, where Sa\'ul A. Blanco was a faculty mentor. Blanco and Luo thank the IU Department of Mathematics for hosting the program, in particular Prof. Ciprian Demeter and Mandie McCarty.

\bibliographystyle{elsarticle-num}
\bibliography{reference}

\end{document}